\documentclass[11pt]{amsart}
\IfFileExists{srcltx.sty}{\usepackage[active]{srcltx}}{}
\usepackage{verbatim}
\usepackage{epsfig,graphicx,color,mathrsfs}
\usepackage{graphicx}
\usepackage{amsmath,amssymb,amsthm,amsfonts}
\usepackage{amssymb}
\usepackage[english]{babel}
\usepackage{xcolor}
\newcommand{\rev}[1]{#1}
\newcommand{\fix}[1]{#1}
\newcommand{\subrev}[1]{#1}

\newif\ifshowasks
\showaskstrue

\usepackage[left=2.7cm,right=2.7cm,top=3cm,bottom=3cm]{geometry}

\newcommand{\R}{{\mathbb R}}

\newcommand{\teta }{\theta }

\numberwithin{equation}{section}
\newtheorem{theorem}{Theorem}[section]
\newtheorem{proposition}[theorem]{Proposition}
\newtheorem{lemma}[theorem]{Lemma}

\newtheorem{definition}[theorem]{Definition}
\newtheorem{remark}[theorem]{Remark}
\theoremstyle{definition}

\renewcommand{\dfrac}{\displaystyle\frac}
\newcommand{\brm}{\begin{remark}\rm}
\newcommand{\erm}{\end{remark}}
\newcommand{\brms}{\begin{remark}\rm}
\newcommand{\erms}{\end{remark}}
\newcommand{\bte}{\begin{theorem}}
\newcommand{\ete}{\end{theorem}}
\newcommand{\bpr}{\begin{proposition}}
\newcommand{\epr}{\end{proposition}}
\newcommand{\ble}{\begin{lemma}}
\newcommand{\ele}{\end{lemma}}
\newcommand{\beq}{\begin{equation}}
\newcommand{\eeq}{\end{equation}}
\newcommand{\bdm}{\begin{displaymath}}
\newcommand{\edm}{\end{displaymath}}
\numberwithin{equation}{section}

\newcommand{\bos}{\begin{remark}\rm}
\newcommand{\eos}{\end{remark}}

\newcommand{\ben}{\begin{enumerate}}
\newcommand{\een}{\end{enumerate}}

\newcommand{\be}{\begin{equation}}
\newcommand{\ee}{\end{equation}}

\title[Critical Hartree equation with Hardy potential]{Qualitative properties of positive solutions to the doubly  critical nonlocal Hartree equation with Hardy potential}

\author[N. Cheng, Z. Liu, Y. Xiao]{Neng Cheng, Zhao Liu, Yingying Xiao}

\address{School of Mathematics Science, Jiangxi Science and Technology Normal University, Nanchang 330038, P. R. China}
\email{chengn1108@126.com}

\address{School of Mathematics Science, Jiangxi Science and Technology Normal University, Nanchang 330038, P. R. China}
\email{liuzhao@mail.bnu.edu.cn}

\address{School of Mathematics Science, Jiangxi Science and Technology Normal University, Nanchang 330038, P. R. China}
\email{wittes163@163.com}
\thanks{%
	\begin{tabular}[t]{@{}l@{}}
	\end{tabular}%
}

\begin{document}
\begin{abstract}
In this paper, we are concerned with the following doubly critical equation
\begin{equation}\nonumber
(-\Delta)^s u=\vartheta\frac{u}{|x|^{2s}}+V(x)u^{2^*_s-2}, \quad u\in \dot{H}^s(\mathbb{R}^N),
\end{equation}
with \subrev{$0<s<1$, $2s<N$}, $V(x):=\frac{1}{|x|^{N-2s}}*u^{2^*_s-1}$, $2^*_s:=\frac{2N}{N-2s}$ and $0<\vartheta< \Lambda_{N,s}$, where $\Lambda_{N,s}$ is the sharp constant of the Hardy-Sobolev inequality. \subrev{We prove the existence of positive solutions by establishing a variant of the Brezis-Lieb lemma. Moreover, we derive the asymptotic behavior to the positive weak solutions with the help of some regularity results.} \rev{Finally, we obtain the radial symmetry and the monotonicity of the weak solutions.}

\end{abstract}

\maketitle
\medskip
\section{Introduction}\label{introdue}
In this paper, we consider the fractional doubly critical equation with Hardy potential
\begin{equation}\label{Eq:P}
(-\Delta)^s u=\vartheta\frac{u}{|x|^{2s}}+V(x)u^{2^*_s-2}, \quad u\in \dot{H}^s(\mathbb{R}^N),
\end{equation}
with \subrev{$0<s<1$, $2s<N$}, $2^*_s:=\frac{2N}{N-2s}$, $V(x):=\frac{1}{|x|^{N-2s}}*u^{2^*_s-1}$,
$0<\vartheta< \Lambda_{N,s}$, $\Lambda_{N,s}$ is
the sharp constant of the Hardy-Sobolev inequality, that is,
\begin{equation}\label{Hardy}
\Lambda_{N,s}\,\int_{\mathbb{R}^N} \frac{u^2(x)}{|x|^{2s}}\,dx
\le
\int_{\mathbb{R}^N} \,|\xi|^{2s} |\mathcal{F}(u)|^2\,d\xi,\quad {\mbox{ for any }} u\in\mathcal{C}^{\infty}_{0}(\mathbb{R}^N),\end{equation}
where $\mathcal{F}(u)$ denotes the Fourier transform of $u$.

$(-\Delta)^s$ $(s\in (0,1))$ is the fractional Laplacian defined as

\begin{equation*}
(-\Delta)^s u:=C_{N,s}\,P.V.\,\int_{\mathbb{R}^N}\frac{u(x)-u(y)}{|x-y|^{N+2s}}\,dy,
\end{equation*}
where P.V. stands for the Cauchy principal value.
\smallskip

PDEs similar to \eqref{Eq:P} arise in the Hartree-Fock theory of the nonlinear Schr\"odinger equations (see \cite{LS}). \subrev{The solution $u$ to \eqref{Eq:P} with $\vartheta=0$ is also a ground state or a stationary solution to the following dynamic Schr\"odinger-Hartree equation}
\begin{equation}\label{aa}
    i\partial_t u +(-\Delta)^s u= (\frac{1}{|x|^{N-2s}}*u^{2^*_s-1} )u^{2^*_s-2}, \quad  (t,x)\in \mathbb{R}\times\mathbb{R}^N,
\end{equation}

The Schr\"odinger-Hartree equations have many interesting applications in the quantum theory of
large systems of non-relativistic bosonic atoms and molecules (see, e.g. \cite{Fr}) and have been quite
intensively studied \rev{(see e.g. \cite{LMZ,MXZ2} and the references therein)}, in which the ground state solution
can be regarded as a crucial criterion or threshold for global well-posedness and scattering in the
focusing case. Therefore, the qualitative properties of solutions to \eqref{Eq:P} \fix{play} an important and fundamental
role in the study of the focusing dynamic Schr\"odinger-Hartree equations \eqref{aa}. For qualitative properties of solutions to Hartree type
equations  involving fractional, higher and arbitrary order Laplacians,
and Choquard equations, we refer to \cite{DFQ,DL,Liu,MZ,MS}
and the references therein.

The nonlocal equation \eqref{Eq:P} is the doubly critical equation which is invariant under the scaling $u\mapsto\eta^{-\frac{N-2s}{2}}u(\frac{\cdot}{\eta})$, the
assumption \subrev{$\dot H^s(\R^N)$} is necessary to guarantee $V(x)=|x|^{-(N-2s)}*u^{2^*_s-1}\in L^{2_s^{*}}(\mathbb{R}^N)$ and hence $V(x)$
is finite and well-defined almost everywhere. In fact, due to Hardy-Littlewood-Sobolev inequality (see \cite{FLS,HLS_1}), one has $V(x)=|x|^{-(N-2s)}*u^{2^*_s-1} \in L^{2_s^{*}}(\mathbb{R}^N)$. More precisely,
$$\|V(x)\|_{L^{2_s^{*}}(\mathbb{R}^N)}\leq C\|u\|_{L^{2_s^{*}}(\mathbb{R}^N)}^{2^*_s-1}, \qquad \forall u\in \dot{H}^s(\R^N).$$
Then it follows from H$\mathrm{\ddot{o}}$lder's inequality and the fractional Sobolev embedding inequality that, for any $u\in \dot{H}^s(\R^N)$,
$$\int_{\mathbb{R}^N}V(x)|u(x)|^{2^*_s-1}\,dx\leq \|V(x)\|_{L^{2_s^{*}}(\mathbb{R}^N)}\|u\|_{L^{2_s^{*}}(\mathbb{R}^N)}^{2^*_s-1}\leq C\left(\int_{\mathbb{R}^N} \int_{\mathbb{R}^N}\frac{|u(x)-u(y)|^2}{|x-y|^{N+2s}}\, dxdy\right)^{2^*_s-1}.$$
Indeed, by using Hardy inequality (see \eqref{hardy-1}), one has
$$\vartheta\int_{\mathbb{R}^N}\frac{u^2}{|x|^{2s}} \,dx\leq \frac{\vartheta}{\Lambda_{N,s}}\frac{C_{N,s}}{2}\int_{\mathbb{R}^N}\int_{\mathbb{R}^N}\frac{(u(x)-u(y))^2}{|x-y|^{N+2s}}\,dx\,dy.$$
It follows that

\begin{equation}\label{sharp}
\begin{aligned}
&\int_{\mathbb{R}^N}\displaystyle\int_{\mathbb{R}^N}\frac{|u(x)|^{2^*_s-1} |u(y)|^{2^*_s-1}}{|x-y|^{N-2s}}\,dxdy\\
&\leq C_{N,s,\vartheta} \displaystyle\left(\frac{C_{N,s}}{2}\int_{\mathbb{R}^N}\int_{\mathbb{R}^N}\frac{|u(x)-u(y)|^2}{|x-y|^{N+2s}}\,dx\,dy
-\vartheta \int_{\mathbb{R}^N}\frac{u^2}{|x|^{2s}}\,dx\right)^{2^*_s-1},
\end{aligned}
\end{equation}
where $C_{N,s,\vartheta}$ is the best constant for the critical embedding inequality \eqref{sharp}, which can be characterized by the following maximization problem
\begin{equation}\label{sharp11}
C_{N,s,\vartheta}:=\sup_{u\in \dot{H}^s(\mathbb{R}^N)\setminus \{0\}}
\dfrac{\displaystyle\int_{\mathbb{R}^N}\displaystyle\int_{\mathbb{R}^N}\frac{|u(x)|^{2^*_s-1} |u(y)|^{2^*_s-1}}{|x-y|^{N-2s}}\,dxdy}{\displaystyle\left(\frac{C_{N,s}}{2}\int_{\mathbb{R}^N}\int_{\mathbb{R}^N}\frac{|u(x)-u(y)|^2}{|x-y|^{N+2s}}\,dx\,dy
-\vartheta \int_{\mathbb{R}^N}\frac{u^2}{|x|^{2s}}\,dx\right)^{2^*_s-1}}.
\end{equation}
The doubly critical nonlocal equation \eqref{Eq:P} is
the Euler-Lagrange equation for the maximization problem \eqref{sharp11}.

\subrev{In the special case $V(x)=u(x)$}, Dipierro, Montoro, Peral and Sciunzi in \cite{DMPS} investigated the following doubly critical nonlocal equation
\begin{equation}
    (-\Delta)^s u=\vartheta\frac{u}{|x|^{2s}}+u^{2^*_s-1}, \quad u\in \dot{H}^s(\mathbb{R}^N).
\end{equation}

Instead of using the extension method of Caffarelli and Silvestre \cite{CSL} or exploiting an equivalent integral equation of Chen, Li and Ou \cite{CLO},
Dipierro, Montoro, Peral and Sciunzi in \cite{DMPS} used \fix{different} approaches to derive the qualitative properties of the solutions, such as the moving plane method for the weak solutions, a ground state representation, suitable weighted fractional Sobolev spaces.
\subrev{Compared to the above results, we would like to mention that the nonlocal nonlinearity $|x|^{-(N-2s)}*u^{2^*_s-1} \cdot u^{2^*_s-2}$ combining with the
presence of the Hardy potential to equation \eqref{Eq:P}
become much more complicated and subtle.} First, we can not simply deduce the existence of solutions by
the classical Brezis-Lieb type lemma \cite{BL}.
To circumvent this difficulty, we establish a variant (for nonlocal nonlinearity) of
the Brezis-Lieb lemma (see \eqref{BL-like}) for the existence.
\rev{Second, 
by establishing pointwise estimates $V:=|x|^{-(N-2s)}*u^{2^*_s-1}\le Cu(x)$ (Lemma~\ref{lem:Vleu}), we can obtain regularity via the Moser iteration method, which has a significant improvement in the proof compared with the form of $u^{2^*_s-1}$.} \subrev{Third, to obtain radial symmetry by using the moving plane method, it is important that the power of the nonlinear term $u^{2^*_s-2}$ is greater than 1 because the Mean Value Theorem holds. However, in the case $0<2^*_s-2\le1$, the Mean Value Theorem is not available directly.} \rev{Fortunately, we can rely on the asymptotic estimate of Theorem~\ref{thm:main} and continue to use the moving plane method to obtain the radial symmetry.}

We now introduce the functional framework used throughout, namely the following Hilbert space.
\begin{definition}
Let $0<s<1$. We define the homogeneous fractional Sobolev space of order $s$ as
$$\dot H^s(\mathbb{R}^N):=\{u\in L^{2^{*}_s}(\mathbb{R}^N)\, :\, |\xi|^s\mathcal{F}(u)(\xi)\in L^2(\mathbb{R}^N)\},$$
namely the completion of $C^{\infty}_0(\mathbb{R}^N)$ under the norm
\begin{equation}\label{eq:fracnorm}
\|u\|^2_{\dot H^s}:=\int_{\mathbb{R}^N}|\xi|^{2s}|\mathcal{F}(u)(\xi)|^2\,d\xi.
\end{equation}
\end{definition}

By Plancherel's identity (see, for instance, \cite{FLS}), the norm \eqref{eq:fracnorm} has the following equivalent expression.
\begin{proposition}\label{antifou}
Let $N\geq 1$ and $0<s<1$. Then for all $u\in \dot H^s(\mathbb{R}^N)$
\begin{equation}\nonumber
 \int_{\mathbb{R}^N}|\xi|^{2s}|\mathcal{F}(u)(\xi)
|^2\, d\xi=\fix{\frac{C_{N,s}}{2}}\int_{\mathbb{R}^N}\int_{\mathbb{R}^N}\frac{|u(x)-u(y)|^2}{|x-y|^{N+2s}}\,dx\,dy.\end{equation}
\end{proposition}

\begin{remark}
By Proposition~\ref{antifou} and a density argument, inequality \eqref{Hardy} can be rewritten as
\begin{equation}\label{hardy-1}
\Lambda_{N,s}\,\int_{\mathbb{R}^N}  \frac{u^2(x)}{|x|^{2s}}\,dx\le \fix{\frac{C_{N,s}}{2}}\int_{\mathbb{R}^N}\int_{\mathbb{R}^N}\frac{|u(x)-u(y)|^2}{|x-y|^{N+2s}}\,dx\,dy, \quad \forall \, u \in  \dot H^s(\mathbb{R}^N).
\end{equation}
\end{remark}

We use the following notion of weak solution.
\begin{definition}\label{def:sol}
We say that $u\in \dot H^s(\mathbb{R}^N)$ is a weak solution to \eqref{Eq:P} \fix{if for every} $\varphi \in \dot H^s(\mathbb{R}^N)$\fix{:}
\begin{equation}\label{1.1bis}
\begin{aligned}
    &\frac 12 C_{N,s}\int_{\mathbb{R}^N}\int_{\mathbb{R}^N}\frac{(u(x)-u(y))
(\varphi(x)-\varphi(y))}{|x-y|^{N+2s}}\,dx\,dy \\
=&\vartheta\int_{\mathbb{R}^N}\frac{u}{|x|^{2s}}\varphi \,dx
+\int_{\mathbb{R}^N}\left(\int_{\mathbb{R}^N}\frac{u^{2^*_s-1}(y)}{|x-y|^{N-2s}}\,dy\right)u^{2^*_s-2}(x)\varphi\,dx.
\end{aligned}
\end{equation}

\end{definition}
\smallskip

\subrev{Here we first show that the problem~\eqref{Eq:P} has a positive solution, according to Definition~\ref{def:sol}. Namely, we have the following:}
\begin{theorem}\label{th:exsolution}
\subrev{Let $0<\vartheta<\Lambda_{N,s}$.} Then problem~\eqref{Eq:P} has a positive solution.
\end{theorem}
\subrev{In order to prove Theorem~\ref{th:exsolution},
we use the Lagrange multipliers technique
to get a solution to~\eqref{Eq:P} and the main difficulty is to prove the compactness.
When proving the existence of the equations with nonlinear Hartree-type term, it is difficult to exploit variational technique without sufficient conditions of compactness. In order to recover the compactness, Brezis-Lieb type lemma plays a crucial role. Thus, we are supposed to establish a variant (for nonlocal nonlinearity) of
the Brezis-Lieb lemma related to Hartree-type problems.}

\smallskip

\subrev{We then deal with the asymptotic behavior of solutions to~\eqref{Eq:P}
near the origin and at infinity.
For this, we use a representation result by Frank, Lieb and Seiringer, see \cite{FLS}. In this way we are able to work with  an equivalent equation  of \eqref{Eq:P}, see  formula~\eqref{eq:cucucucrucucu} and then define a new nonlocal problem in some weighted fractional space. A similar procedure has been developed  in \cite{AMPP} and \cite{AMPP1} in order to solve some different elliptic and parabolic problems.
For more literatures on a representation result or some weighted fractional space, please refer to \cite{AB, A, DMPS, FLS} and the references therein.
In particular, we first provide some regularity results
(see Subsections~\ref{sec:infi} and~\ref{sec:harn}).
Then, the asymptotic analysis is contained in the following:}

\begin{theorem}\label{thm:main}
Let $0<\vartheta<\Lambda_{N,s}$, and let $u\in\dot{H}^s(\R^N)$ be a positive solution to \eqref{Eq:P}.
Then, there exist \fix{two constants $c,C>0$, depending only on $N,s$ and $\vartheta$,} such that
\begin{equation}\label{eq:sdafdsfa}
\frac{c}{\Big(|x|^{1-\eta_{\rev{\vartheta}}}(1+|x|^{2\eta_{\rev{\vartheta}}})\Big)^{\frac{N-2s}{2}}}\leq u(x)\leq \frac{C}{\Big(|x|^{1-\eta_{\rev{\vartheta}}}(1+|x|^{2\eta_{\rev{\vartheta}}})\Big)^{\frac{N-2s}{2}}}, \quad \text{in}\,\,\mathbb{R}^N\setminus \{0\},
\end{equation}
where
\begin{equation}\label{4.16bis}
\eta_{\rev{\vartheta}}= 1-\frac{2\alpha_{\rev{\vartheta}}}{N-2s},
\end{equation}
and $\alpha_{\rev{\vartheta}}\in (0, (N-2s)/2)$ is the unique solution of \eqref{eq:alpha}.
\end{theorem}

\subrev{The last result that we prove in this paper is the radial symmetry and monotonic decreasing of solutions to~\eqref{Eq:P}. That is, we have the following:}
\begin{theorem}\label{thm:radiality}
\rev{Assume that $0< \vartheta< \Lambda_{N,s}$}. Let $u\in C(\mathbb{R}^N\setminus \{0\})$ be a positive solution to \eqref{Eq:P} (in the sense of the Definition \ref{def:sol}). Then $u$ is radially symmetric and \rev{monotonically} decreasing in $|x|$. Namely, there exists some strictly decreasing function $U:(0,+\infty)\rightarrow (0,+\infty)$ such that
$$u(x)=U(r), \quad r=|x|.$$
\end{theorem}
\subrev{Moreover, the presence of the Hardy potential in equation \eqref{Eq:P} makes it difficult to deal with the Hartree-type term.}
\subrev{In the local case, symmetry results of this type are usually obtained by the moving plane method, which goes back to the seminal works of Alexandrov \cite{A} and Serrin \cite{S}, see also \cite{GNN}.}
\subrev{For this reason, in order to prove the radial symmetry of every solution to \eqref{Eq:P}, we use an approach based on the moving plane method in  $\mathbb{R}^N$ for weak solutions of the equation.}
\subrev{There is a vast literature on results of the radial symmetry of solutions by the moving plane method, the moving sphere method. We just name some of them, for examples, please
refer to \cite{BMS,CD,CLL,CLO,CLLi,CHM,DQ,DLQ,DSV,GLMY,LLW0,Li,LiY,LLW,LZhu1,LZhu2,Wei,YZZ} and the associated references.}

\smallskip

The paper is organized as follows. In Section~\ref{sec:existence} we prove the existence of a solution to~\eqref{Eq:P} and Theorem~\ref{th:exsolution}. In Section~\ref{sec:Asymptotic} we investigate the behavior of solutions to \eqref{Eq:P} near the origin and at infinity and prove Theorem~\ref{thm:main}. This analysis does not use any symmetry of the solutions and serves as an input for the next section. In Section~\ref{sec:symmetry}, using the asymptotic estimate just obtained, we introduce a maximum/comparison principle and perform the moving plane method, obtaining the radial symmetry and monotone decay of Theorem~\ref{thm:radiality}.

\

\noindent {\bf Notation.} Generic fixed and numerical constants will be denoted by
$C$ (with subscript in some case) and they will be allowed to vary within a single line or formula.

\section{Existence: the maximization problem and proof of Theorem~\ref{th:exsolution}}\label{sec:existence}

This section proves existence of a solution to \eqref{Eq:P}. We work with the following maximization problem
\begin{equation}\label{eq:max}
\Phi(\vartheta):=\sup_{u\in \dot{H}^s(\mathbb{R}^N)\setminus \{0\}}\Psi(u),
\end{equation}
where
$$
\Psi(u):=
\dfrac{\displaystyle\int_{\mathbb{R}^N}\displaystyle\int_{\mathbb{R}^N}\frac{|u(x)|^{2^*_s-1} |u(y)|^{2^*_s-1}}{|x-y|^{N-2s}}\,dxdy}{\displaystyle\left(\frac{C_{N,s}}{2}\int_{\mathbb{R}^N}\int_{\mathbb{R}^N}\frac{|u(x)-u(y)|^2}{|x-y|^{N+2s}}\,dx\,dy
-\vartheta \int_{\mathbb{R}^N}\frac{u^2}{|x|^{2s}}\,dx\right)^{2^*_s-1}}.
$$
It is useful to introduce the continuous bilinear form $\mathcal L: \dot{H}^s(\mathbb{R}^N)\times \dot{H}^s(\mathbb{R}^N)\rightarrow \mathbb{R}$, defined by
\begin{equation}\label{eq:bilinear}
\mathcal L(u,v):=\frac{C_{N,s}}{2}\int_{\mathbb{R}^N}\int_{\mathbb{R}^N}|x-y|^{-(N+2s)}(u(x)-u(y))(v(x)-v(y))\,dx\,dy-\vartheta\int_{\mathbb{R}^N}|x|^{-2s}u\cdot v\,dx,
\end{equation}
and the quadratic form $\tilde{\mathcal L}: \dot{H}^s(\mathbb{R}^N)\rightarrow \mathbb{R}$, defined by
\begin{equation}\label{eq:quadraticccc}
\tilde{\mathcal L}(u):=\mathcal L(u,u)=\frac{C_{N,s}}{2}\int_{\mathbb{R}^N}\int_{\mathbb{R}^N}|x-y|^{-(N+2s)}|u(x)-u(y)|^2\,dx\,dy-\vartheta\int_{\mathbb{R}^N}|x|^{-2s}u^2\,dx.
\end{equation}
Note that, for $0\le \vartheta < \Lambda_{N,s}$, the Hardy inequality \eqref{hardy-1} shows that $(\tilde{\mathcal L}(u))^{1/2}$ is an equivalent norm on $\dot{H}^s(\mathbb{R}^N)$. It also follows from the Hardy and Hardy-Littlewood-Sobolev inequalities that $\Phi(\vartheta)$ is finite.

Moreover, every maximizer $u$ of \eqref{eq:max} remains optimal under the rescaling
\begin{equation}\label{eq:scalinginvariance}
\eta^{-\frac{N-2s}{2}}u\Big(\frac{\cdot}{\eta}\Big),\quad \eta >0,
\end{equation}
that is, every function obtained from $u$ by the rescaling in \eqref{eq:scalinginvariance} is again a maximizer of \eqref{eq:max}.

The existence result relies on the refined Sobolev inequality of \rev{\cite[Theorem 1.1]{PP}, applied with $r=2$}. A key fact in the proof of Theorem~\ref{th:exsolution} is that every $u\in \dot H^s(\R^N)$ satisfies
\begin{equation}\label{eq:Morrey}
\|u\|_{L^{2_s^*}}\leq C\|u\|^{\theta}_{\dot H^s}\|u\|^{1-\theta}_{\mathcal L^{2,N-2s}},
\end{equation}
where $2/2_s^*\leq \teta<1$ and $\|\cdot\|_{\mathcal L^{2,N-2s}}$ denotes the norm in the Morrey space $\mathcal L^{2,N-2s}$, that is
\begin{equation}\label{eq:MorreyNorm}
\|u\|^2_{\mathcal L^{2,N-2s}}:=\underset{R>0,\, x\in \mathbb{R}^N}{\sup}\frac{R^{N-2s}}{|B_R(x)|}\int_{B_R(x)}|u|^2\,dz.
\end{equation}

\rev{We begin with a variant of the Brezis-Lieb lemma for double integrals with a homogeneous kernel. The statement is simple and may be of independent use, so we formulate it in a general form: neither the exponent $p$ nor the order $\alpha$ of the kernel needs to be critical.}
\begin{lemma}\label{lemma:BLgeneral}
Let $N\geq 1$, $0<\alpha<N$ and $p>1$, and set $r:=2N/(2N-\alpha)$, so that
\[
\frac{2}{r}+\frac{\alpha}{N}=2 .
\]
Let $(u_n)_{n\in\mathbb{N}}$ be a bounded sequence in $L^{pr}(\mathbb{R}^N)$ such that $u_n\to u$ a.e. in $\mathbb{R}^N$. Then
\begin{equation}\label{BL-general}
\begin{aligned}
\lim_{n\to\infty}\Bigg(&\int_{\mathbb{R}^N}\int_{\mathbb{R}^N}\frac{|u_n(x)|^{p}|u_n(y)|^{p}}{|x-y|^{\alpha}}\,dx\,dy
-\int_{\mathbb{R}^N}\int_{\mathbb{R}^N}\frac{|u_n(x)-u(x)|^{p}|u_n(y)-u(y)|^{p}}{|x-y|^{\alpha}}\,dx\,dy\Bigg)\\
&=\int_{\mathbb{R}^N}\int_{\mathbb{R}^N}\frac{|u(x)|^{p}|u(y)|^{p}}{|x-y|^{\alpha}}\,dx\,dy.
\end{aligned}
\end{equation}
The same conclusion holds, with the same proof, for any nonnegative measurable kernel $k$ on $\mathbb{R}^N\times\mathbb{R}^N$ satisfying $k(x,y)\le C|x-y|^{-\alpha}$.
\end{lemma}
\begin{proof}[\textnormal{\textbf{Proof of Lemma~\ref{lemma:BLgeneral}}}]
For brevity, write
\[
B[f,g]:=\int_{\mathbb{R}^N}\int_{\mathbb{R}^N}\frac{f(x)g(y)}{|x-y|^{\alpha}}\,dx\,dy,\qquad\quad B[f]:=B[f,f],
\]
so that, in particular, $B[f,g]\le C\|f\|_{L^{r}(\mathbb{R}^N)}\|g\|_{L^{r}(\mathbb{R}^N)}$ for all $f,g\in L^{r}(\mathbb{R}^N)$, thanks to the Hardy-Littlewood-Sobolev inequality (see \cite{FLS,HLS_1}) and the choice of $r$. Since
\[
|u_n|^p=\big(|u_n|^p-|u_n-u|^p\big)+|u_n-u|^p,
\]
expanding $B[|u_n|^p]$ yields
\begin{equation}\label{BL-split}
B[|u_n|^p]-B[|u_n-u|^p]=B[g_n]+2B[g_n,h_n],
\end{equation}
where $g_n:=|u_n|^p-|u_n-u|^p$ and $h_n:=|u_n-u|^p$. We claim that
\begin{equation}\label{BL-claims}
g_n\to|u|^p\quad\mbox{strongly in }L^{r}(\mathbb{R}^N),\qquad\qquad h_n\rightharpoonup0\quad\mbox{weakly in }L^{r}(\mathbb{R}^N).
\end{equation}

\textbf{Step 1.} We first prove the strong convergence in \eqref{BL-claims}. By Fatou's lemma, $\|u\|_{L^{pr}(\mathbb{R}^N)}\le C$. Let $\epsilon>0$. By homogeneity, there exists $C(\epsilon)>0$ such that for every $a,b\in\mathbb{R}$,
\begin{equation}\label{eq:BL}
    \Big||a+b|^{p}-|a|^{p}-|b|^{p} \Big|^{r}\leq \epsilon|a|^{pr}+C(\epsilon)|b|^{pr}.
\end{equation}
Indeed, using $|X+Y|^{r}\le 2^{r-1}(|X|^{r}+|Y|^{r})$, the Mean Value Theorem and the weighted Young inequality, one obtains
\begin{equation*}
    \begin{split}
        \Big||a+b|^{p}-|a|^{p}-|b|^{p}\Big|^{r}
        &\leq 2^{r-1}\Big(\big||a+b|^{p}-|a|^{p}\big|^{r}+|b|^{pr}\Big)\\
        &\leq 2^{r-1}\Big(p^{r}\big(|a+b|^{p-1}+|a|^{p-1}\big)^{r}|b|^{r}+|b|^{pr}\Big)\\
        &\leq 2^{r-1}p^{r}\Big(\big(|a|^{(p-1)r}|b|^{r}+|b|^{pr}\big)+|b|^{pr}\Big)\\
        &\leq 2^{r-1}p^{r}\Big(\epsilon^{'}|a|^{pr}+C(\epsilon^{'},p,r)|b|^{pr}\Big)
        =:\epsilon|a|^{pr}+C(\epsilon)|b|^{pr},
    \end{split}
\end{equation*}
where in the last inequality we used the weighted Young inequality in the form $|a|^{(p-1)r}|b|^{r}=\big(|a|^{pr}\big)^{\frac{p-1}{p}}\big(|b|^{pr}\big)^{\frac1p}\le\frac{p-1}{p}\,\epsilon^{'}|a|^{pr}+\frac1p\,\epsilon^{\prime-\frac{p-1}{p}}|b|^{pr}$.

We now deduce from Fatou's lemma and \eqref{eq:BL} (applied with $a=u_n-u$ and $b=u$) that
\begin{equation*}
    \begin{split}
        \int_{\mathbb{R}^N}C(\epsilon)|u|^{pr}\,dx
        &\le \mathop{\underline{\lim}}\limits_{n\to \infty} \int_{\mathbb{R}^N}\Big(\epsilon |u_n-u|^{pr}+C(\epsilon)|u|^{pr}-\big||u_n|^{p}-|u_n-u|^{p}-|u|^{p}\big|^{r}\Big)dx\\
        &\le\big(2C\big)^{pr}\epsilon+ \int_{\mathbb{R}^N}C(\epsilon)|u|^{pr}\,dx-\mathop{\overline{\lim}}\limits_{n\to \infty} \int_{\mathbb{R}^N} \big||u_n|^{p}-|u_n-u|^{p}-|u|^{p}\big|^{r}\,dx.
    \end{split}
\end{equation*}
Since $\epsilon>0$ is arbitrary, it follows that
\[
\lim_{n \to \infty} \int_{\mathbb{R}^N}\big||u_n|^{p}-|u_n-u|^{p}-|u|^{p}\big|^{r}\, dx=0,
\]
namely, $g_n-|u|^{p}\to0$ strongly in $L^{r}(\mathbb{R}^N)$ as $n\to\infty$. This proves the first claim in \eqref{BL-claims}.

\textbf{Step 2.} We next prove the weak convergence in \eqref{BL-claims}. The sequence $(h_n)$ is bounded in $L^{r}(\mathbb{R}^N)$ and $h_n\to0$ a.e. in $\mathbb{R}^N$. Since $r>1$, a standard consequence of uniform integrability yields $h_n\rightharpoonup0$ weakly in $L^{r}(\mathbb{R}^N)$, which is the second claim in \eqref{BL-claims}.

\textbf{Step 3.} We now pass to the limit in \eqref{BL-split}. By the strong convergence in \eqref{BL-claims} and the continuity of $B$ on $L^{r}(\mathbb{R}^N)\times L^{r}(\mathbb{R}^N)$, we have $B[g_n]\to B[|u|^{p}]$. Moreover,
\[
B[g_n,h_n]=B[g_n-|u|^{p},h_n]+B[|u|^{p},h_n]
\le C\|g_n-|u|^{p}\|_{L^{r}(\mathbb{R}^N)}\|h_n\|_{L^{r}(\mathbb{R}^N)}+B[|u|^{p},h_n]\to0,
\]
again by \eqref{BL-claims}. Combining this with \eqref{BL-split}, we obtain \eqref{BL-general}.
\end{proof}

\begin{proof}[\textnormal{\textbf{Proof of Theorem \ref{th:exsolution}}}]  We first choose the maximizing sequence $U_n$ to consist of radially symmetric, radially decreasing functions, that is, $U_n(x)=U_n(|x|)$.
Indeed, let us initially consider a maximizing sequence $\{u_n\}\in \dot{H}^s(\mathbb{R}^N)$ for  \eqref{eq:max}.  Without loss of generality, the functions $u_n$ may be assumed nonnegative almost everywhere in $\mathbb{R}^N$, which is ensured by replacing $u_n(x)$ with $|u_n(x)|$ if necessary.

The function $U_n(x)$ is defined by $U_n(x):=u_n^{\rev{*}}(x)$, where $u^*$ denotes the decreasing rearrangement of $u$, defined so that every positive level set of $u$ has finite measure, namely
$$u^*(x)=\inf \Big\{ t>0\, \big|\, |\{y\in \mathbb{R}^N\,|\, u(y)>t\}|\leq \omega_N|x|^N \Big\},$$
where $\omega_N$ \fix{denotes the volume of the unit ball in $\R^N$}. It follows from the application of a Polya-Szeg\"o type inequality (see~\cite{YJP}) that
\begin{equation}\nonumber
\frac{C_{N,s}}{2}\int_{\mathbb{R}^N}\int_{\mathbb{R}^N}\frac{|u^*(x)-u^*(y)|^2}{|x-y|^{N+2s}}\,dx\,dy\leq \frac{C_{N,s}}{2}\int_{\mathbb{R}^N}\int_{\mathbb{R}^N}\frac{|u(x)-u(y)|^2}{|x-y|^{N+2s}}\,dx\,dy,
\end{equation}
and, it also follows from rearrangement properties (\cite{BLL}) that
\begin{equation}\nonumber
\begin{split}
\int_{\mathbb{R}^N}\frac{(u^*)^2}{\fix{|x|^{2s}}}\, dx&\geq \int_{\mathbb{R}^N}\frac{u^2}{\fix{|x|^{2s}}}\, dx,\\
 \displaystyle\int_{\mathbb{R}^N}\displaystyle\int_{\mathbb{R}^N}\frac{|u^{*}(x)|^{2^*_s-1}|u^{*}(y)|^{2^*_s-1}}{|x-y|^{N-2s}}\,dxdy&\geq \displaystyle\int_{\mathbb{R}^N}\displaystyle\int_{\mathbb{R}^N}\frac{|u(x)|^{2^*_s-1} |u(y)|^{2^*_s-1}}{|x-y|^{N-2s}}\,dxdy.
\end{split}
\end{equation}
Therefore, ${U_n}$ is verified to be a maximizing sequence of radial and decreasing functions for~\eqref{eq:max}. By exploiting the homogeneity property of \eqref{eq:quadraticccc}, a standard normalization is applied, which allows us to assume that $\tilde{\mathcal L}(U_n)=1$ for all $n$ and
\begin{equation}\label{eq:shjaghsdanuei}
\displaystyle\int_{\mathbb{R}^N}\displaystyle\int_{\mathbb{R}^N}\frac{|U_n(x)|^{2^*_s-1}|U_n(y)|^{2^*_s-1}}{|x-y|^{N-2s}}\,dxdy \rightarrow \Phi(\vartheta)>0,\quad\text{as }\,\,  n\rightarrow +\infty.
\end{equation}

We next show that a suitable rescaling of $U_n$, denoted by $\hat U_n$, has a nontrivial weak limit, that is
\begin{equation}\label{2.7bis}
\hat U_n \rightharpoonup U \not\equiv 0 \quad \text{in } \dot{H}^s(\mathbb{R}^N)
\quad {\mbox{ as }} n\to+\infty.
\end{equation}
To prove this, we first note that \eqref{eq:Morrey} and \eqref{eq:shjaghsdanuei} give
$$0< \delta\le\|U_n\|_{\mathcal L^{2,N-2s}},
$$
for a positive constant $\delta$.

\fix{Since} \eqref{eq:MorreyNorm} holds for all $n\in \mathbb{N}$, it follows that there exist $R_n>0$ and $x_n\in\R^N$ such that
\begin{equation}\label{eq:morreyconsequence}
 0<\delta^{'}\leq\frac{\int_{B_{R_n}(x_n)}|U_n(z)|^2\, dz}{R^{2s}_n},
\end{equation}
for a positive constant $\delta^{'}$, newly defined and independent of $n$.

Let us now introduce the sequence $\hat U_n$, whose members are radial and decreasing functions:
$$\hat U_n(x):=\left(\frac{1}{R_n}\right)^{-\frac{N-2s}{2}}U_n(R_nx).$$
Recalling the rescaling invariance \eqref{eq:scalinginvariance} and the fact that $\tilde{\mathcal L}(U_n)=1$, it follows that
\begin{equation}\label{starrrr}
\begin{split}
&\displaystyle\int_{\mathbb{R}^N}\displaystyle\int_{\mathbb{R}^N}\frac{|\hat U_n(x)|^{2^*_s-1}|\hat U_n(y)|^{2^*_s-1}}{|x-y|^{N-2s}}\,dxdy \rightarrow \Phi(\vartheta)>0,\quad\text{as }\,\,  n\rightarrow +\infty.
\end{split}
\end{equation}
Furthermore, using the scaling invariance \eqref{eq:scalinginvariance} again,
we still have
$$\|\hat U_n\|_{\dot H^s}\leq C<\infty,$$
and
\begin{equation}\label{usare}
\tilde{\mathcal L}(\hat U_n)=1.\end{equation}
It follows that for some $U\in \dot H^s(\mathbb{R}^N)$, a subsequence of ${\hat U_n}$ converges weakly to $U$ in $\dot H^s(\mathbb{R}^N)$ as $n\to+\infty$.
Therefore, to complete the proof of~\eqref{2.7bis}, it is left to show that
\begin{equation}\label{2.7ter}
U \not\equiv 0.
\end{equation}
This is achieved by performing a variable substitution in \eqref{eq:morreyconsequence}, from which it is derived that
\begin{equation}\label{eq:morreyconsequence1}
0< \delta^{'}\leq\int_{B_{1}(\hat x_n)}|\hat U_n(x)|^2\, dx,
\end{equation}
where~$\hat x_n:=x_n/R_n$. We distinguish two cases.

\textbf{Case 1.} Assume that, upon passing to a subsequence, the sequence of points $\hat x_n$ converges to some $x_0$ as $n\to \infty$. We then select a compact set $\mathcal K$ sufficiently large so that $B_2(x_0)\subset \mathcal K$. Applying \eqref{eq:morreyconsequence1} again yields that, for all sufficiently large $n$,
$$
0<\delta^{'} \leq \int_{B_{1}(\hat x_n)}|\hat U_n(x)|^2\, dx\leq \int_{\mathcal K}|\hat U_n(x)|^2\, dx.
$$
It therefore follows from the strong $L^2$ convergence on $\mathcal K$ that
$$ 0<\delta^{'}\leq\int_{\mathcal K}|U(x)|^2 ,$$
and then
 $U\not\equiv0$.  This shows~\eqref{2.7ter} in this case.

\textbf{Case 2.} Assume that, upon passing to a subsequence, $\hat x_n \rightarrow \infty$ as $n\to \infty$. Inequality \eqref{eq:morreyconsequence1} implies the existence, for every $n$, of a set $A_n$ with positive Lebesgue measure such that $\hat U_n(x)>0$ for $x \in A_n$. Since the functions $\hat U_n$ are radially symmetric and decreasing, the following inequality holds for every $n$:
\begin{equation*}
0<\delta^{'}\leq \int_{B_{1}(\hat x_n)}|\hat U_n(x)|^2\, dx=\int_{B_{1}(0)}|\hat U_n(x+\hat x_n)|^2\, dx\leq\int_{B_{2}(0)}|\hat U_n(x)|^2\, dx.
\end{equation*}
Consequently, the compactness of the embedding $\dot{H}^s(\mathbb{R}^N)\hookrightarrow L^p_{\text{loc}}(1\leq p<2_s^*)$ (see~\cite[Corollary~$7.2$]{DPV12}) allows us to conclude that
$$0<\delta^{'}\leq\int_{B_{2}(0)}|U(x)|^2 ,$$
and thus $U\not\equiv0$. This concludes the proof of~\eqref{2.7ter} in this case as well.
Having finished the proof of~\eqref{2.7ter}, we obtain~\eqref{2.7bis}.

The fact that ${\hat U_n}$ is a maximizing sequence now leads to the proof that
\begin{equation}\label{2.8bisbis}
{\mbox{$\hat U_n \rightarrow U$ in $ \dot{H}^s(\mathbb{R}^N)$, as $n \to \infty$.}}
\end{equation}
To prove this, we observe that, recalling~\eqref{eq:bilinear}
and~\eqref{eq:quadraticccc},
\begin{equation}\label{eq:bilinear1}
\tilde{\mathcal L}(U)+\tilde{\mathcal L}(\hat U_n-U)=1+o(1),
\end{equation}
where~$o(1)$ denotes a quantity tending to zero as~$n\to+\infty$.
Actually, by~\eqref{2.7bis},
$$\mathcal{L}(U,\hat U_n-U)\rightarrow 0\quad  {\mbox{ as }}n\to+\infty,$$
together with~\eqref{usare}, we have
\begin{equation*}
    \begin{split}
        1=\tilde{\mathcal L}(\hat U_n)&=\tilde{\mathcal L}(U+ \hat U_n- U)\\
        &=\tilde{\mathcal L}(U)+\tilde{\mathcal L}(\hat U_n-U)+2\mathcal{L}(U,\hat U_n- U)\\
        &=\tilde{\mathcal L}(U)+\tilde{\mathcal L}(\hat U_n-U)+o(1),
    \end{split}
\end{equation*}
which implies that~\eqref{eq:bilinear1}.

Moreover, \rev{by the compact embedding $\dot{H}^s(\mathbb{R}^N)\hookrightarrow L^p_{loc},\, 1\leq p<2_s^*$ (see~\cite[Corollary $7.2$]{DPV12}), we have that $\hat U_n\rightarrow U$ a.e. in $\mathbb{R}^N$. In order to prove~\eqref{2.8bisbis}, we shall apply Lemma~\ref{lemma:BLgeneral}, stated and proved above in a slightly more general form.}

\rev{Taking $\alpha=N-2s$ and $p=2^*_s-1$, so that $r=\frac{2N}{N+2s}=\frac{2^*_s}{2^*_s-1}$ and $pr=2^*_s$, and applying Lemma~\ref{lemma:BLgeneral} with $u_n=\hat U_n$ (a bounded sequence in $L^{2^*_s}(\mathbb{R}^N)$ converging a.e. to $U$), we obtain the following variant of the Brezis-Lieb lemma:}
\begin{equation}\label{BL-like}
    \begin{split}
    &\lim_{n\to \infty} \left(\int_{\mathbb{R}^N}(\frac{1}{|x|^{N-2s}}*|\hat U_n|^{2^*_s-1})|\hat U_n|^{2^*_s-1}\,dx- \int_{\mathbb{R}^N}(\frac{1}{|x|^{N-2s}}*|\hat U_n-U|^{2^*_s-1})|\hat U_n-U|^{2^*_s-1} \,dx\right)\\
    =&\int_{\mathbb{R}^N}(\frac{1}{|x|^{N-2s}}*|U|^{2^*_s-1})|U|^{2^*_s-1}\,dx.
    \end{split}
\end{equation}

Using \eqref{BL-like}, we may write
\begin{eqnarray}\nonumber
\Phi(\vartheta)&=&\lim_{n\rightarrow+\infty}\displaystyle\int_{\mathbb{R}^N \times \mathbb{R}^N}\frac{|\hat U_n(x)|^{2^*_s-1} |\hat U_n(y)|^{2^*_s-1}}{|x-y|^{N-2s}}\,dxdy\\\nonumber
&=&\lim_{n\rightarrow+\infty}\int_{\mathbb{R}^N \times \mathbb{R}^N}\frac{|\hat U_n(x)-U(x)|^{2^*_s-1} |\hat U_n(y)-U(y)|^{2^*_s-1}}{|x-y|^{N-2s}}\,dxdy\\\nonumber
&&+ \int_{\mathbb{R}^N \times \mathbb{R}^N}\frac{| U(x)|^{2^*_s-1} |U(y)|^{2^*_s-1}}{|x-y|^{N-2s}}\,dxdy\\\nonumber
&\leq&\Phi(\vartheta)\Big(\underset{n\rightarrow +\infty}{\lim}\,\tilde{\mathcal{L}}(\hat U_n-U)\Big)^{2^*_s-1}+\Phi(\vartheta)\Big(\tilde{\mathcal{L}}(U)\Big)^{2^*_s-1}\\\nonumber
&\leq& \Phi(\vartheta)\Big(\underset{n\rightarrow +\infty}{\lim}\,\tilde{\mathcal{L}}(\hat U_n-U)+\tilde{\mathcal{L}}(U)\Big)^{2^*_s-1}\\\nonumber
&=& \Phi(\vartheta)\big(1+o(1)\big),
\end{eqnarray}
where the last equality follows from \eqref{eq:bilinear1}. Moreover, since $U\not\equiv0$,  it follows that $\tilde{\mathcal{L}}(U)=1$ and~$\underset{n\rightarrow +\infty}{\lim}\,\tilde{\mathcal{L}}(\hat U_n-U)=0$, i.e., $\hat U_n \rightarrow U$ strongly in $ \dot{H}^s(\mathbb{R}^N)$ as $n\to \infty$(recall that~$(\tilde{\mathcal L}(\cdot))^{1/2}$ is an equivalent norm
in~$\dot{H}^s(\mathbb{R}^N)$). This establishes~\eqref{2.8bisbis}.

Consequently, \eqref{2.8bisbis} and the fractional Sobolev embedding give $\hat U_n\to U$ strongly in $L^{2^*_s}(\R^N)$. Moreover, $U$ is a maximizer of \eqref{eq:max}. A standard Lagrange multiplier argument then yields a solution of \eqref{Eq:P}, and the proof of Theorem~\ref{th:exsolution} is complete.
\end{proof}

\section{Asymptotic analysis of solutions to equation \eqref{Eq:P}}\label{sec:Asymptotic}

In this section we study the behavior of solutions of \eqref{Eq:P} near the origin and at infinity, and prove Theorem~\ref{thm:main}.

\subsection{A representation formula and an equivalent nonlocal problem}
\hfill \\

Our starting point is the ground state representation of Frank, Lieb and Seiringer, see \cite[page 935]{FLS}, which we recall in the following form.

\begin{lemma}\label{lemma:fls} (Ground State Representation) Let $0<\alpha<{(N-2s)}/{2}$ and let $u\in C^{\infty}_0(\mathbb{R}^N \setminus \{0\})$. Set $v_{\alpha}(x):=|x|^{\alpha}u(x)$.
Then
\begin{equation}\label{eq:fralieser}
\begin{split}
    &\frac{C_{N,s}}{2}\int_{\mathbb{R}^N}\int_{\mathbb{R}^N}\frac{|u(x)-u(y)|^2}{|x-y|^{N+2s}}\,dx\,dy
-(\Lambda_{N,s}+\Phi_{s,N}(\alpha))\int_{\mathbb{R}^N}|x|^{-2s}|u(x)|^2\,dx\\
=&\frac{C_{N,s}}{2}\int_{\mathbb{R}^N}\int_{\mathbb{R}^N}\frac{|v_{\alpha}(x)-v_{\alpha}(y)|^2}{|x-y|^{N+2s}}\frac{dx}{|x|^\alpha}\frac{dy}{|y|^\alpha},
\end{split}
\end{equation}
where $ \Phi_{s,N}(\cdot)$ is given by
\begin{equation}\label{eq:gamma}
\Phi_{s,N}(\alpha)=2^{2s}\left(\frac{\Gamma(\frac{\alpha+2s}{2})\Gamma(\frac{N-\alpha}{2})}{\Gamma(\frac{N-\alpha-2s}{2})\Gamma(\frac{\alpha}{2})}-\frac{\Gamma^2(\frac{N+2s}{4})}{\Gamma^2(\frac{N-2s}{4})}\right).
\end{equation}
\end{lemma}

As shown in \cite[Lemma 3.2]{FLS}, the function $\Phi_{s,N}(\cdot)$ is negative and strictly increasing on $(0,(N-2s)/2)$, and $\Phi_{s,N}((N-2s)/2)=0$. Equivalently,

\begin{proposition}\cite[Lemma 3.2]{FLS}\label{pr:surjective}
Consider the function
\begin{eqnarray}\nonumber
\Psi_{s,N}:\Big[0, \frac{N-2s}{2}\Big]\,\, &\rightarrow& \,\, [0, \Lambda_{N,s}]\\\nonumber
\alpha \,\, &\rightarrow& \,\, \Psi_{s,N}(\alpha):=\Lambda_{N,s}+\Phi_{s,N}(\alpha),
\end{eqnarray}
with $\Phi_{s,N}(\cdot)$ defined in \eqref{eq:gamma}. Then $\Psi_{s,N}$ is strictly increasing and surjective.
\end{proposition}

For $\rev{\vartheta} \in (0,\Lambda_{N,s})$ in \eqref{Eq:P}, it follows from Proposition \ref{pr:surjective} that there exists a unique $\alpha \in (0, (N-2s)/2)$ satisfying
\begin{equation}\label{eq:alpha}
\Psi_{s,N}(\alpha)=\rev{\vartheta}.
\end{equation}
The solution to \eqref{eq:alpha} will be represented by the symbol  $\alpha_\rev{\vartheta}$.

Consequently, via \eqref{1.1bis} with $\varphi:=u$ and \eqref{eq:fralieser}, where
$v_{\alpha}(x):=|x|^{\alpha}u(x)$ and $\alpha=\alpha_\rev{\vartheta}$ is given by \eqref{eq:alpha}, we obtain
\begin{equation}\label{eq:cucucucrucucu}
\begin{split}
   \int_{\mathbb{R}^N}\int_{\mathbb{R}^N} \frac{u^{2^*_s-1}(x)u^{2^*_s-1}(y)}{|x-y|^{N-2s}}\,dxdy&=\frac{C_{N,s}}{2}\int_{\mathbb{R}^N}\int_{\mathbb{R}^N}
\frac{|u(x)-u(y)|^2}{|x-y|^{N+2s}}\,dx\,dy\\&\qquad-\rev{\vartheta}\int_{\mathbb{R}^N}|x|^{-2s}|u(x)|^2\,dx
\\&=\frac{C_{N,s}}{2}\int_{\mathbb{R}^N}\int_{\mathbb{R}^N}\frac{|v_{\alpha}(x)-v_{\alpha}(y)|^2}
{|x-y|^{N+2s}}\frac{dx}{|x|^\alpha}\frac{dy}{|y|^\alpha}\\
&=\int_{\mathbb{R}^N}\int_{\mathbb{R}^N} \frac{v_\alpha^{2^*_s-1}(x)v_\alpha^{2^*_s-1}(y)}{|x|^{\alpha ({2^*_s-1})}|x-y|^{N-2s}|y|^{\alpha ({2^*_s-1})}}\,dxdy.
\end{split}
\end{equation}
This identity is the weak counterpart of the formal substitution $u=|x|^{-\alpha}v_\alpha$: it equates the
weighted energy of $v_\alpha$ with the weighted Hartree term, and it is the only place where the ground
state representation is used below.
This leads us to define the space $\dot H^{s,\alpha}(\mathbb{R}^N)$
as the closure of $C^{\infty}_0(\mathbb R^N)$ relative to the norm
$$\| \phi\|_{\dot H^{s,\alpha}(\mathbb{R}^N)}= \left(\int_{\R^N}\frac{|\phi(x)|^{2^*_s}}{|x|^{\alpha 2^*_s}}
\,dx\right)^{\frac{1}{2^*_s}} +
\left(\int_{\mathbb{R}^N}\int_{\mathbb{R}^N}\frac{|\phi(x)-\phi(y)|^2}{|x-y|^{N+2s}}\frac{dx}
{|x|^\alpha}\frac{dy}{|y|^\alpha}\right)^{\frac12}.$$
We also define
$$ \dot W^{s,\alpha}(\R^N):=\{\phi:\R^N\to\R {\mbox{ measurable }}: \| \phi\|_{\dot H^{s,\alpha}(\mathbb{R}^N)}<+\infty\}.$$
It follows from, e.g.,~\cite{DV} that the spaces $\dot W^{s,\alpha}(\R^N)$ and $\dot H^{s,\alpha}(\R^N)$ coincide.

\begin{remark} \label{rem:density}
(i) Lemma \ref{lemma:fls} in particular implies that the constant $\Lambda_{N,s}$ appearing in the Hardy–Sobolev inequality~\eqref{Hardy} is both optimal and unattainable.

(ii) The statement of Lemma \ref{lemma:fls} indicates that equality \eqref{eq:fralieser} is valid for functions belonging to $C^{\infty}_0(\mathbb{R}^N \setminus {0})$. In fact, the result holds for the larger space $u\in \dot{H}^s(\R^N)$ by a density argument, as referenced in Lemma 4.4 of \cite{DMPS}.
\end{remark}

Lemma~\ref{lemma:fls} provides a ground state representation, which enables the conversion of problem~\eqref{Eq:P} into a nonlocal problem formulated in weighted spaces. More precisely, let $u\in \dot{H}^s(\mathbb{R}^N)$ be the weak solution of \eqref{Eq:P}, and let $v_{\alpha}$ be defined as above.
It then follows from Lemma \ref{lemma:fls}, Remark~\ref{rem:density} and \cite{AB} that~$v_{\alpha}\in  \dot H^{s,\alpha}(\R^N)$.

The operator~$(-\Delta_{\alpha})^s$ is now presented, defined through the duality product
\begin{equation}\label{operatoralpha}
\fix{\langle}(-\Delta_{\alpha})^s v,\phi\fix{\rangle}\rev{:=\frac{C_{N,s}}{2}}\int_{\mathbb{R}^N}\int_{\mathbb{R}^N}
\frac{(v(x)-v(y))(\phi(x)-\phi(y))}{|x-y|^{N+2s}}\frac{dx}{|x|^\alpha}\frac{dy}{|y|^\alpha},
\end{equation}
for any~$\phi\in \dot H^{s,\alpha}(\R^N)$. \rev{Here the normalization constant $C_{N,s}/2$ is the same as in the weak formulation \eqref{1.1bis} of $(-\Delta)^s$ (and in \eqref{eq:fralieser}). With this convention the identity \eqref{eq:cucucucrucucu} translates verbatim into the weak formulation \eqref{eq:valfa} below, and no rescaling of the operator is needed.}
Within this framework, $v_\alpha$ is a weak solution of the weighted problem
\begin{equation}\label{eq:valfa}
\begin{split}
&\rev{\frac{C_{N,s}}{2}}\int_{\mathbb{R}^N}\int_{\mathbb{R}^N}
\frac{(v(x)-v(y))(\phi(x)-\phi(y))}{|x-y|^{N+2s}}\frac{dx}{|x|^\alpha}\frac{dy}{|y|^\alpha}\\
&\qquad=\int_{\mathbb{R}^N }\left(\int_{\mathbb{R}^N } \frac{v^{2^*_s-1}(y)}{|x-y|^{N-2s}|y|^{\alpha ({2^*_s-1})}}dy\right)\,\frac{v^{2^*_s-2}(x)}{|x|^{\alpha ({2^*_s-1})}}\phi(x)\,dx
\end{split}
\end{equation}
for every $\phi\in \dot H^{s,\alpha}(\R^N)$.
\fix{Let us indicate how \eqref{eq:valfa} follows from \eqref{1.1bis}: testing \eqref{1.1bis} with $\varphi=|x|^{-\alpha}\phi$, $\phi\in C^\infty_0(\R^N\setminus\{0\})$, and using the polarized form of \eqref{eq:fralieser} together with $\Psi_{s,N}(\alpha_\vartheta)=\vartheta$, the Hardy terms cancel, and a density argument extends the identity to every $\phi\in\dot H^{s,\alpha}(\R^N)$.}
\rev{In the sequel, for brevity, we shall write $\int_{\mathbb{R}^N} f\,(-\Delta_\alpha)^s g\,dx$ for the duality pairing $\langle(-\Delta_\alpha)^s g,f\rangle$.}
In summary, the application of the ground state representation allows us to absorb the Hardy potential, at the expense of now dealing with the singular-coefficient elliptic operator $(-\Delta_{\alpha})^s$.

Furthermore, to determine the precise behavior of the solution $u$ to~\eqref{Eq:P} near the origin and at infinity, it suffices to derive an  $L^\infty$ estimate and establish the Harnack inequality for $v_\alpha$.
This objective forms the central focus of the forthcoming Subsections~\ref{sec:infi} and~\ref{sec:harn}.

\medskip

\subsection{A regularity result: the $L^{\infty}$ estimate}\label{sec:infi}
\hfill \\

This subsection is devoted to the $L^\infty$ bound for weak solutions of \eqref{eq:valfa}. We begin with a structural property of the self-consistent potential. This is the only place where the convolution structure of $V$ enters the regularity theory.

\rev{\begin{lemma}\label{lem:Vleu}
Let $u\in\dot H^s(\R^N)$ be a nonnegative weak solution of \eqref{Eq:P}. Then there exists a constant $C=C(N,s)>0$ such that
\begin{equation}\label{eq:Vleu}
V(x)\le C\,u(x)\qquad\text{for a.e. }x\in\mathbb{R}^N .
\end{equation}
\end{lemma}

\begin{proof}[\textnormal{\textbf{Proof of Lemma~\ref{lem:Vleu}}}]
Let $\Phi(x)=c_{N,s}|x|^{-(N-2s)}$ be the fundamental solution of $(-\Delta)^s$, that is, $(-\Delta)^s\Phi=\delta_0$, and set
\[
z:=\Phi*u^{2^*_s-1}=c_{N,s}V,\qquad b:=c_{N,s}^{-1},
\]
so that $V=bz$ and $(-\Delta)^sz=u^{2^*_s-1}$. We first verify that $z\in\dot H^s(\R^N)$. Put $f:=u^{2^*_s-1}$. Since $u\in\dot H^s(\R^N)$ and $0<s<N/2$, Sobolev's inequality gives $u\in L^{2^*_s}(\R^N)$, hence
\[
f\in L^{(2^*_s)'}(\R^N),\qquad \|f\|_{L^{(2^*_s)'}(\R^N)}\le\|u\|^{2^*_s-1}_{L^{2^*_s}(\R^N)} .
\]
In Fourier variables $\widehat z(\xi)=\kappa_{N,s}|\xi|^{-2s}\widehat f(\xi)$ with $\kappa_{N,s}>0$, so that $(-\Delta)^{s/2}z$ is the Riesz potential of order $s$ of $f$. Accordingly the linear functional $g\mapsto\int_{\R^N}fg$ is bounded on $\dot H^s(\R^N)$, with
\[
\Bigl|\int_{\R^N}fg\Bigr|\le\|f\|_{L^{(2^*_s)'}(\R^N)}\|g\|_{L^{2^*_s}(\R^N)}\le S\,\|f\|_{L^{(2^*_s)'}(\R^N)}\|g\|_{\dot H^s(\R^N)} ,
\]
where $S$ denotes the constant of Sobolev's inequality. By the Riesz representation theorem, and by the uniqueness of the weak solution in $\dot H^s(\R^N)$ of $(-\Delta)^sw=f$, its representing vector is $z$. Therefore
\begin{equation}\label{eq:zHs}
\|z\|_{\dot H^s(\R^N)}\le S\,\|u\|^{2^*_s-1}_{L^{2^*_s}(\R^N)} .
\end{equation}
Moreover, for every $\varphi\in\dot H^s(\R^N)$,
\begin{equation}\label{eq:system}
\langle(-\Delta)^su,\varphi\rangle=\vartheta\int_{\R^N}\frac{u\varphi}{|x|^{2s}}+b\int_{\R^N}zu^{q}\varphi,
\qquad
\langle(-\Delta)^sz,\varphi\rangle=\int_{\R^N}u^{q+1}\varphi .
\end{equation}
Set $k:=b^{-1/2}$, $h:=z-ku$ and $w:=h^{+}$. Since $w$ is the positive part of a function in $\dot H^s(\R^N)$, we have $w\in\dot H^s(\R^N)$. Subtracting the two identities in \eqref{eq:system} and testing with $w$ gives
\[
\langle(-\Delta)^sh,w\rangle=\int_{\R^N}\bigl(u^{q+1}-kb\,zu^{q}\bigr)w\,dx-\vartheta k\int_{\R^N}\frac{uw}{|x|^{2s}}\,dx .
\]
On $\{w>0\}$ one has $z=ku+w$ and $k^2b=1$. Hence
\[
u^{q+1}-kb\,zu^{q}=u^{q}\bigl[u-kb(ku+w)\bigr]=u^{q}\bigl[u-k^2bu-kbw\bigr]=-kbu^{q}w,
\]
and therefore
\[
\langle(-\Delta)^sh,w\rangle=-kb\int_{\R^N}u^{q}w^{2}\,dx-\vartheta k\int_{\R^N}\frac{uw}{|x|^{2s}}\,dx\le0 .
\]
On the other hand, $(a-b)(a^{+}-b^{+})\ge|a^{+}-b^{+}|^{2}$ for all $a,b\in\R$, whence
$\langle(-\Delta)^sh,w\rangle\ge\langle(-\Delta)^sw,w\rangle\ge0$. Thus $\langle(-\Delta)^sw,w\rangle=0$ and the Sobolev inequality gives $w\equiv0$, that is, $z\le ku$. Recalling $V=bz$ and $k=b^{-1/2}$ gives \eqref{eq:Vleu} with $C=b^{1/2}$.
\end{proof}}

\begin{proposition}\label{pro: linfty}
Let $0<s<\min\{1,N/2\}$ and $\alpha\in(0,(N-2s)/2)$. Let $v\in\dot H^{s,\alpha}(\R^N)$ be a nonnegative weak solution of the weighted problem~\eqref{eq:valfa}. Set $W=|x|^{\alpha}V$ and $d\nu=|x|^{-\alpha 2^*_s}dx$. Then $v\in L^{\infty}(\R^N)$.
\end{proposition}

\begin{proof}[\textnormal{\textbf{Proof of Proposition~\ref{pro: linfty}}}]
Set $q:=2^*_s-2$ and recall that $W\,d\nu=V|x|^{-\alpha(2^*_s-1)}dx$ and that $v=|x|^{\alpha}u$. By Lemma~\ref{lem:Vleu},
\begin{equation}\label{eq:Wleqv}
W(x)=|x|^{\alpha}V(x)\le C|x|^{\alpha}u(x)=C\,v(x)\qquad\text{for a.e. }x\in\mathbb{R}^N,
\end{equation}
hence $Wv^{q}\le Cv^{2^*_s-1}$. Consequently the weak formulation \eqref{eq:valfa} gives, for every nonnegative $\varphi\in\dot H^{s,\alpha}(\R^N)$,
\begin{equation}\label{eq:subsol}
\langle(-\Delta_\alpha)^sv,\varphi\rangle\le C\int_{\R^N}v^{2^*_s-1}\varphi\,d\nu .
\end{equation}

We proceed by iteration in the scale of $L^{p}(d\nu)$ norms. For $\beta\ge1$ and $L>0$ set
\[
F_L(t):=t\min\{t,L\}^{\beta-1},\qquad G_L(t):=t\min\{t,L\}^{2\beta-2}\qquad(t\ge0).
\]
Both maps are Lipschitz and vanish at $t=0$, hence $F_L(v),G_L(v)\in\dot H^{s,\alpha}(\R^N)$. Since $F_L'^{\,2}\le\beta^{2}G_L'$ on $(0,L)$ and on $(L,\infty)$, the Cauchy--Schwarz inequality gives, for $a\ge b\ge0$,
\[
|F_L(a)-F_L(b)|^{2}\le\beta^{2}(a-b)\bigl(G_L(a)-G_L(b)\bigr),
\]
and the case $b\ge a$ follows by symmetry. Integrating this inequality against the kernel of $\langle(-\Delta_\alpha)^s\cdot,\cdot\rangle$, using \eqref{eq:subsol} with $\varphi=G_L(v)$, and using $v^{2^*_s-1}G_L(v)=v^{2^*_s-2}F_L(v)^{2}$, we obtain
\begin{equation}\label{eq:Fest}
S\,\|F_L(v)\|^{2}_{L^{2^*_s}(d\nu)}\le\langle(-\Delta_\alpha)^sF_L(v),F_L(v)\rangle\le\beta^{2}\langle(-\Delta_\alpha)^sv,G_L(v)\rangle\le C\beta^{2}\int_{\R^N}v^{2^*_s-2}F_L(v)^{2}\,d\nu,
\end{equation}
where $S=S(N,s,\alpha)$ is the constant of the weighted Sobolev inequality.

We first take $\beta=\beta_1:=2^*_s/2$ and put $A:=C/S$. Since $F_L(v)\le v^{\beta_1}$, splitting at a level $m>0$ and applying H\"older's inequality with exponents $\frac{2^*_s}{2^*_s-2}$ and $\frac{2^*_s}{2}$ give
\[
\int_{\R^N}v^{2^*_s-2}F_L(v)^{2}\,d\nu
\le m^{2^*_s-2}\int_{\R^N}v^{2^*_s}\,d\nu
+\Bigl(\int_{\{v>m\}}v^{2^*_s}\,d\nu\Bigr)^{\frac{2^*_s-2}{2^*_s}}\|F_L(v)\|^{2}_{L^{2^*_s}(d\nu)} .
\]
Since $v\in L^{2^*_s}(d\nu)$, the tail factor tends to $0$ as $m\to\infty$. Fix $m$ so that $A\beta_1^{2}\bigl(\int_{\{v>m\}}v^{2^*_s}d\nu\bigr)^{(2^*_s-2)/2^*_s}\le\frac12$. Absorbing the last term into the left-hand side of \eqref{eq:Fest} yields an estimate independent of $L$,
\[
\|F_L(v)\|^{2}_{L^{2^*_s}(d\nu)}\le2A\beta_1^{2}m^{2^*_s-2}\|v\|^{2^*_s}_{L^{2^*_s}(d\nu)} .
\]
Letting $L\to+\infty$ and using monotone convergence, we get $v\in L^{2^*_s\beta_1}(d\nu)$.

We then iterate this gain. Let $\beta_{j+1}$ be defined by $2\beta_{j+1}+2^*_s-2=2^*_s\beta_j$. Then $\beta_{j+1}-1=\frac{2^*_s}{2}(\beta_j-1)$, so $\beta_j\to+\infty$ and $2(\beta_{j+1}-1)=2^*_s(\beta_j-1)$. Assume inductively that $I_j:=\int_{\R^N}v^{2^*_s\beta_j}d\nu<+\infty$. Letting $L\to+\infty$ in \eqref{eq:Fest} with $\beta=\beta_{j+1}$ gives
\[
I_{j+1}^{2/2^*_s}\le A\beta_{j+1}^{2}I_j .
\]
With $B_j:=I_j^{1/[2^*_s(\beta_j-1)]}$, raising the last inequality to the power $\frac{1}{2(\beta_{j+1}-1)}$ yields $B_{j+1}\le D_jB_j$, where $D_j:=(A\beta_{j+1}^{2})^{1/[2(\beta_{j+1}-1)]}$. Since $\beta_j$ grows geometrically, $\sum_j\log^{+}D_j<+\infty$, hence $B_j\le M$ for some $M>0$ and all $j$.

Collecting the two steps, if $u\not\equiv0$, then for every $t>M$ Chebyshev's inequality gives
\[
\nu(\{v>t\})\le t^{-2^*_s\beta_j}I_j\le\Bigl(\frac{M}{t}\Bigr)^{2^*_s\beta_j}\longrightarrow0\qquad(j\to\infty),
\]
so that $\nu(\{v>t\})=0$ for every $t>M$, that is, $v\le M$ almost everywhere. Since $|x|^{-\alpha 2^*_s}$ is positive and finite almost everywhere, $\nu$ and the Lebesgue measure have the same null sets, and $v\in L^{\infty}(\R^N)$.
\end{proof}

\subsection{Harnack inequality for $v_\alpha$}\label{sec:harn}
\hfill \\

We shall use the following weak Harnack inequality, proved in \cite{AMPP}.

\begin{theorem}\label{thm:peralabdellaoui}
Let~$\alpha\in(0,(N-2s)/2)$ and let $v\in \dot H^{s,\alpha}(\R^N)$\fix{, $v\not\equiv0$,} be a nonnegative weak solution of the weighted problem \eqref{eq:valfa}.
Then, for  $\fix{1\le\kappa<\frac{N}{N-2s}}$, the following inequality holds
\begin{equation}\label{main}
\fix{C(\kappa,N,s,\alpha)}
\inf_{B_{\frac{3}{2}r}}v\ge \Big(\int_{B_r}v^\kappa d\mu(x)\Big)^{\frac 1\kappa}, \quad d\mu(x):=
\dfrac{dx}{|x|^{2\alpha}}.
\end{equation}
\end{theorem}

To simplify the notation, $B_r(0)$ is denoted by $B_r$, and we recall that $d\mu=dx/|x|^{2\alpha}$.

\begin{remark}\label{rem:harnack-scope}
Theorem~\ref{thm:peralabdellaoui} is \cite[Theorem 3.3]{AMPP}, and we do not reproduce its proof.
We only verify that its hypotheses are satisfied. First, $v\not\equiv0$, $v\ge0$, and the right-hand side of \eqref{eq:valfa} is nonnegative, so that $v$ is a nonnegative supersolution of $(-\Delta_\alpha)^sv=0$. Second, the weight $|x|^{-2\alpha}$ is admissible in the sense of \cite{HKM}, and the functional framework for $\dot H^{s,\alpha}(\R^N)$ is that of \cite{DV} and \cite[Appendix B]{AMPP1}. Third, $\fix{1\le\kappa<N/(N-2s)}$. The source term in \cite[Theorem 3.3]{AMPP} is assumed strictly positive. As noted there,
this only ensures that the solution does not vanish identically, while the proof uses solely the sign of the
supersolution inequality. Hence the theorem applies verbatim to our nontrivial nonnegative solutions.
\end{remark}

\subsection{Proof of Theorem \ref{thm:main}.}
\hfill \\

We begin with the behavior of $u$ near the origin. Set
$$v_{\alpha_{\rev{\vartheta}}}(x)=|x|^{\alpha_{\rev{\vartheta}}}u(x),$$
with $R_0>0$. The Harnack inequality (Theorem~\ref{thm:peralabdellaoui}) gives
\begin{equation}\label{eq:asmp1}
\fix{c_0\leq
\int_{B_{R_0}}v\,d\mu\leq C_H\inf_{B_{\frac32R_0}}v_{\alpha_{\rev{\vartheta}}}(x),}
\end{equation}
for some positive constant $c_0$.
Proposition~\ref{pro: linfty} then gives a positive constant $C_0$ such that
\begin{equation}\label{eq:asmp2}
v_{\alpha_{\rev{\vartheta}}}(x) \leq C_0, \quad x\in B_{R_0}.
\end{equation}
Combining \eqref{eq:asmp1} and \eqref{eq:asmp2} with the identity $v_{\alpha_{\rev{\vartheta}}}(x)=|x|^{\alpha_{\rev{\vartheta}}}u(x)$ gives
\begin{equation}\nonumber
C_0|x|^{-\alpha_{\rev{\vartheta}}}\geq u(x) \geq c_0|x|^{-\alpha_{\rev{\vartheta}}}
\quad \text{in}\,\,B_{R_0}.
\end{equation}
By \eqref{4.16bis},
\begin{equation}\label{eq:stima1}
C_0|x|^{(1-\eta_{\rev{\vartheta}})\frac{2s-N}{2}}\geq u(x)
\geq c_0|x|^{(1-\eta_{\rev{\vartheta}})\frac{2s-N}{2}} \quad \text{in}\,\,B_{R_0}.
\end{equation}

The behavior of $u$ at infinity is read off from the fractional Kelvin transform (see, for instance, \cite[Proposition A.1]{quim}): with the inversion $x\mapsto x^\star=x/|x|^2$ in the unit sphere, set
\begin{equation}\label{eq:ukelvin}
u^\star(x):=\frac{1}{|x|^{N-2s}}u(x^\star).
\end{equation}
Then \cite[Proposition A.1]{quim} gives
\begin{equation}\label{eq:ashgadlhasghg}(-\Delta)^su^\star(x)
=|x|^{-(N+2s)}(-\Delta)^su(x^\star), \quad x\neq0.
\end{equation}
It follows formally from \eqref{Eq:P} and \eqref{eq:ashgadlhasghg} that
\begin{eqnarray*}
(-\Delta)^su^\star(x)&=&
|x|^{-(N+2s)} \left[\rev{\vartheta} \frac{u\left(\frac{x}{|x|^2}\right)}{\left|\frac{x}{|x|^2}\right|^{2s}}+\left(\int_{\mathbb{R}^N}\frac{u^{2^*_s-1}(y)}{|\frac{x}{|x|^2}-y|^{N-2s}}\, dy\right)u^{2^*_s-2}\left(\frac{x}{|x|^2}\right)\right]\\
&=&\rev{\vartheta} \,u^\star(x)|x|^{-2s}+|x|^{2s-N}\left(\int_{\mathbb{R}^N}\frac{u^{2^*_s-1}(y)}{|\frac{x}{|x|^2}-y|^{N-2s}}\, dy\right)(u^\star)^{2^*_s-2},  \quad x\neq0.
\end{eqnarray*}
Calculating
\begin{eqnarray*}
    &&\int_{\mathbb{R}^N}\frac{u^{2^*_s-1}(y)}{|\frac{x}{|x|^2}-y|^{N-2s}}\, dy\\
    &=&\int_{\mathbb{R}^N}\frac{u^{2^*_s-1}(\frac{z}{|z|^2})}{|\frac{x}{|x|^2}-\frac{z}{|z|^2}|^{N-2s}}\, \frac{dz}{|z|^{2N}} \qquad(y=\frac{z}{|z|^2})\\
    &=&|x|^{N-2s}\int_{\mathbb{R}^N}\frac{u^{2^*_s-1}(\frac{z}{|z|^2})}{|x-z|^{N-2s}}\, \frac{dz}{|z|^{N+2s}}\\
    &=&|x|^{N-2s}\int_{\mathbb{R}^N}\frac{(u^\star)^{2^*_s-1}(z)}{|x-z|^{N-2s}}\,dz
\end{eqnarray*}
Furthermore, it follows from \cite[Lemma 2.2 and Corollary 2.3]{FW} that $u^\star$ belongs to $\dot{H}^s(\mathbb{R}^N)$ and weakly \fix{solves}
\begin{equation}\label{eq:u^*}
(-\Delta)^su^\star(x)
=\rev{\vartheta}\frac{u^\star(x)}{|x|^{2s}}+(\frac{1}{|x|^{N-2s}}*(u^\star)^{2^*_s-1}){\big(u^\star\big)}^{2^*_s-2} \quad {\mbox{ in }}
\R^N\setminus\{0\}.
\end{equation}
Arguing as at the beginning of the proof, for every fixed $R_{\infty}>0$ there exist positive constants $c_{\infty}$ and $C_{\infty}$ such that
\begin{equation}\label{eq:stima2}
C_{\infty}|x|^{-\alpha_{\rev{\vartheta}}}\geq u^\star(x)
\geq c_{\infty}|x|^{-\alpha_{\rev{\vartheta}}} \quad \text{in}\,\,B_{\frac{1}{R_{\infty}}}.
\end{equation}
Combined with the definition provided in \eqref{eq:ukelvin}, a scaling back in \eqref{eq:stima2} yields
\begin{equation}\label{eq:stima22}
C_{\infty}|x|^{(1+\eta_{\rev{\vartheta}})\frac{2s-N}{2}}\geq u(x) \geq c_{\infty}|x|^{(1+\eta_{\rev{\vartheta}})\frac{2s-N}{2}}
\quad \text{in}\,\,\mathbb{R}^N\setminus B_{R_{\infty}}.
\end{equation}
By a suitable redefinition of constants, \eqref{eq:stima1} and \eqref{eq:stima22} give \eqref{eq:sdafdsfa}, with $c$ and $C$ depending only on $N,s$ and $\vartheta$. This proves Theorem~\ref{thm:main}.

\section{Symmetry of Solutions and proof of Theorem~\ref{thm:radiality}}\label{sec:symmetry}

This section shows that every positive solution of \eqref{Eq:P} is radially symmetric about the origin and strictly decreasing in $|x|$, as asserted in Theorem~\ref{thm:radiality}.

\subsection{Comparison principles}
\hfill \\

Building on the work of Silvestre (see Section 2 of \cite{Si}), a maximum/comparison principle was established in \cite{DMPS}, and it is this principle that makes the moving plane method work in the next subsection, see Subsection~\ref{subec rad}.

This step requires the introduction of some notation. Consider a function~$\omega\in\dot{H}^s(\mathbb{R}^N)\cap C(\overline\Omega)$. We say that~$\omega$ satisfies
\[
(-\Delta)^s\omega\geq 0, \quad\qquad\text{in}\,\,\Omega,
\]
if
\begin{equation}\nonumber
\frac{C_{N,s}}{2}\int_{\mathbb{R}^N}\int_{\mathbb{R}^N}\frac{(\omega(x)-\omega(y))(\varphi(x)-\varphi(y))}
{|x-y|^{N+2s}}\,dx\,dy\geq 0,
\end{equation}
for any nonnegative test function $\varphi$ with compact support in $\Omega$.

Assume that $x=(x_1,x_2,\cdots,x_N)\in\mathbb{R}^N$, for any~$\lambda \in \mathbb{R}$, define
\begin{equation}\label{sigma l}
\Sigma_\lambda:=\Big\{x\in \mathbb{R}^N | x_1< \lambda\Big\}
\end{equation}
and
\begin{equation}\label{T l}
T_{\lambda}:=\Big\{x\in \mathbb{R}^N |x_1=\lambda\Big\}.
\end{equation}
Denote
\begin{equation}\label{x lambda}
x_\lambda:=(2\lambda-x_1,x_2,\cdots,x_N).
\end{equation}

With these notations, we introduce the following maximum principle (Proposition 3.1 of \cite{DMPS}):

\begin{proposition}\label{gfjhbgfjhfjhjnbncbncbcnvakodkod}
(maximum principle \cite{DMPS}) Let $\lambda\in\mathbb{R}$ and $\Omega\subset \subset\Sigma_{\lambda}$ be a bounded open set. Let also~$\omega\in\dot{H}^s(\mathbb{R}^N)\cap C(\overline\Omega)$ that satisfies
\[
(-\Delta)^s\omega\geq 0,\qquad\text{in}\,\,\Omega\,.
\]
Assume that $\omega$ is nonnegative in $\Sigma_\lambda$ and odd with respect to the hyperplane $T_\lambda$.

Then, either $\omega\equiv0$ in~$\mathbb{R}^N$ or~$\omega>0$ in~$\Omega$.
\end{proposition}

\subsection{Radial symmetry  of the solutions}\label{subec rad}
\hfill \\

In this subsection we prove radial symmetry and monotonicity for every solution $u\in\dot{H}^s(\R^N)$ of \eqref{Eq:P}, by means of the moving plane method (see \cite{BMS,JW3} for the method in nonlocal bounded domains). Without loss of generality we argue in the $x_1$-direction.

For $\lambda\in\R$, let $\Sigma_\lambda$ and $T_\lambda$ be the half-space and the hyperplane defined in \eqref{sigma l} and \eqref{T l}, and for $x=(x_1,\dots,x_N)\in\R^N$ let $x_\lambda$ be its reflection, see \eqref{x lambda}. We set $u_\lambda(x):=u(x_\lambda)$. Points of $\R^N\times\R^N$ are denoted by $(x,y)$.

With these notations, for every $\varphi\in\dot H^s(\R^N)$,
\begin{eqnarray*}
&&\frac{C_{N,s}}{2}\int_{\mathbb{R}^N}\int_{\mathbb{R}^N}\frac{(u_\lambda(x)-u_\lambda(y))(\varphi(x)-\varphi(y))}{|x-y|^{N+2s}}\,dx\,dy\\
&=&\frac{C_{N,s}}{2}\int_{\mathbb{R}^N}\int_{\mathbb{R}^N}\frac{(u(x_\lambda)-u(y_\lambda))(\varphi(x)-\varphi(y))}{|x-y|^{N+2s}}\,dx\,dy\\
&=&\frac{C_{N,s}}{2}\int_{\mathbb{R}^N}\int_{\mathbb{R}^N}\frac{(u(t)-u(z))(\varphi(t_\lambda)-\varphi(z_\lambda))}{|t_\lambda-z_\lambda|^{N+2s}}\,dt\, dz\\
&=&\frac{C_{N,s}}{2}\int_{\mathbb{R}^N}\int_{\mathbb{R}^N}\frac{(u(t)-u(z))(\varphi(t_\lambda)-\varphi(z_\lambda))}{|t-z|^{N+2s}}\,dt\,dz\\
&=& \vartheta\int_{\mathbb{R}^N}\frac{u(t)}{|t|^{2s}}\,\varphi(t_\lambda)\,dt +\int_{\mathbb{R}^N}\left(\int_{\mathbb{R}^N}\frac{u^{2^*_s-1}(z)}{|t-z|^{N-2s}}\, dz \right)u^{2^*_s-2}(t)\varphi(t_\lambda)\,dt\\
&=&\vartheta\int_{\mathbb{R}^N}\frac{u_\lambda(x)}{|x_\lambda|^{2s}}\,\varphi(x)\,dx +\int_{\mathbb{R}^N}\left(\int_{\mathbb{R}^N}\frac{u^{2^*_s-1}(y)}{|x_\lambda-y|^{N-2s}}\, dy \right)u_\lambda^{2^*_s-2}(x)\varphi(x)\,dx,
\end{eqnarray*}
The computation uses the changes of variables $t=x_\lambda$ and $z=y_\lambda$, together with \eqref{1.1bis}. Since $\dot H^s(\R^N)$ is invariant under the reflection $x\mapsto x_\lambda$, the reflected function $\varphi(x_\lambda)$ belongs to $\dot H^s(\R^N)$ and is admissible as a test function in \eqref{1.1bis}.

Consequently, with $V_\lambda(x):=\int_{\mathbb{R}^N}\frac{u^{2^*_s-1}(y)}{|x_\lambda-y|^{N-2s}}\,dy$, the function $u_\lambda$ is a weak solution of
\begin{equation}\label{hgdhgdhfgjssfgsf}
(-\Delta)^s u_\lambda=\vartheta\frac{u_\lambda}{|x_\lambda|^{2s}}+V_\lambda(x)u_\lambda^{2^*_s-2}, \quad\text{in}\,\, \mathbb{R}^N.
\end{equation}

We first show that $u$ blows up at the origin.
\begin{lemma}\label{hfksdkhfksfhkfhdjb}
Let~\rev{$0< \vartheta< \Lambda_{N,s}$} and let $u$ be a positive  solution to  \eqref{Eq:P}, in the sense of Definition~\ref{def:sol}. Then
\begin{equation}\label{eq:liminfinito}
\lim_{|x|\rightarrow 0}u(x)=+\infty.
\end{equation}
\end{lemma}

\begin{proof}[\textnormal{\textbf{Proof of Lemma~\ref{hfksdkhfksfhkfhdjb}}}] \rev{We first record a lower bound away from the origin. Since $V(x)\ge0$ and $\vartheta>0$, $u$ is a nonnegative supersolution of the linear equation $(-\Delta)^s u\ge0$ in $B_2(0)\setminus\{0\}$. Hence the classical interior weak Harnack inequality for supersolutions of the (unweighted) fractional Laplacian (\cite{AMPP, AMPP1, DKP}) -- which is a standard estimate, entirely independent of the weighted Harnack theory developed later in Section~\ref{sec:harn} for the operator $(-\Delta_\alpha)^s$ -- yields
the strict lower bound $\displaystyle\inf_{B_2(0)} u>\delta>0$, for some $\delta>0$. Specifically, with this same constant $\delta$,}
$$(-\Delta )^s u(x)=\vartheta\frac{u}{|x|^{2s}}+V(x)u^{2^*_s-2}\ge \rev{\vartheta}\delta|x|^{-2s},\quad x\in  B_2(0).$$

Now, let~$w$ be the solution to the problem
$$
\begin{cases}
(-\Delta )^s w(x)= \rev{\vartheta}\delta|x|^{-2s},\quad x\in  B_1(0)\\
w(x)=0, \quad x\in \mathbb{R}^N\setminus B_1(0).
\end{cases}
$$
A comparison yields that $u\ge w$ in $B_1(0)$.
Therefore, establishing Lemma~\ref{hfksdkhfksfhkfhdjb} reduces to proving that
\begin{equation}\label{lim1432}
\lim_{|x|\rightarrow 0}w(x)=+\infty.\end{equation}
Using the Green function method for the fractional Laplacian, we define $\tilde{w}(x):=(\rev{\vartheta}\delta|x|^{-{2s}})* (\fix{c_{N,s}}|x|^{-(N-2s)})$, where  \fix{$\Phi_{N,s}(x)=c_{N,s}|x|^{-(N-2s)}$ denotes the fundamental solution of $(-\Delta)^s$ (here $c_{N,s}$ is the standard constant, not to be confused with the constant $C_{N,s}$ of \eqref{1.1bis})}. Thus, for $|x|:=1/n$, we obtain
\begin{eqnarray*}
\tilde{w}(x)&\geq &\fix{c_{N,s}}\,\rev{\vartheta}\delta \int_{B_\tau(0)}|y|^{-2s}|x-y|^{2s-N}\,dy\\
&\geq&\tilde{C}\int_{B_\tau(0)}\frac{|y|^{-2s}}{|y|^{N-2s}+(\frac{1}{n})^{N-2s}}\,dy \rightarrow +\infty
\end{eqnarray*}
as $n\rightarrow +\infty$, i.e., as $|x|\rightarrow 0$.

The function $w-\tilde{w}$ can be further noted to be harmonic in $B_1(0)$ and hence bounded in $B_{1/2}(0)$ (for instance, as per \cite[Proposition 4.1.1]{maria}). It follows from these considerations that \eqref{lim1432} holds, thereby providing the required conclusion.
\end{proof}

\rev{\begin{lemma}\label{lem:SharpV}
Assume that there exist $R_1>0$ and $0<c_1\le c_2$ such that
\begin{equation}\label{two-sided}
c_1|x|^{-\beta_\infty}\le u(x)\le c_2|x|^{-\beta_\infty}\qquad\mbox{for }|x|\ge R_1,
\end{equation}
where \fix{$\beta_\infty:=(1+\eta_\vartheta)\frac{N-2s}{2}=N-2s-\alpha_\vartheta$ is the exponent in Theorem~\ref{thm:main} for $|x|\to\infty$, and $c_1,c_2$ are the constants appearing in \eqref{eq:sdafdsfa}}. Then there is $C>0$ such that, for every $|x|\ge R_1$,
\begin{equation}\label{Vdecay}
\begin{gathered}
V(x)=\Big(\frac{1}{|\cdot|^{N-2s}}*u^{2^*_s-1}\Big)(x)\le C|x|^{-\gamma_V},\\
\gamma_V:=\min\{N-2s,\,(2^*_s-1)\beta_\infty-2s\}.
\end{gathered}
\end{equation}
\end{lemma}
\begin{proof}[\textnormal{\textbf{Proof of Lemma~\ref{lem:SharpV}}}]
We split the convolution into the regions $|y|<|x|/2$, $|x|/2\le|y|\le2|x|$ and $|y|>2|x|$.
In the first one $|x-y|\ge|x|/2$, hence, by \eqref{two-sided},
\[
\begin{split}
\int_{|y|<|x|/2}\frac{u^{2^*_s-1}(y)}{|x-y|^{N-2s}}\,dy
&\le C|x|^{-(N-2s)}\Big(\fix{\textstyle\int_{|y|<R_1}u^{2^*_s-1}(y)\,dy}+\int_{R_1}^{|x|/2}r^{-(2^*_s-1)\beta_\infty+N-1}\,dr\Big)\\
&\le C|x|^{-\gamma_V},
\end{split}
\]
where $\gamma_V=N-2s$ if $(2^*_s-1)\beta_\infty>N$ and $\gamma_V=(2^*_s-1)\beta_\infty-2s$ otherwise.
In the second region $u^{2^*_s-1}(y)\le C|x|^{-(2^*_s-1)\beta_\infty}$ and
$\int_{|x-y|\le3|x|}|x-y|^{-(N-2s)}dy\le C|x|^{2s}$, so that this contribution is at most
$C|x|^{-(2^*_s-1)\beta_\infty+2s}$. In the third region $|x-y|\ge|y|/2$, hence
\[
\int_{|y|>2|x|}\frac{u^{2^*_s-1}(y)}{|x-y|^{N-2s}}\,dy
\le C\int_{2|x|}^{\infty}r^{-(2^*_s-1)\beta_\infty+N-1-(N-2s)}\,dr=C|x|^{-(2^*_s-1)\beta_\infty+2s}.
\]
Since $\min\{N-2s,(2^*_s-1)\beta_\infty-2s\}\le(2^*_s-1)\beta_\infty-2s$, the three contributions are bounded
by $C|x|^{-\gamma_V}$ for $|x|\ge R_1$.
\end{proof}}

We are now in a position to complete the proof
of Theorem~\ref{thm:radiality}.

\begin{proof}[\textnormal{\textbf{Proof of Theorem~\ref{thm:radiality}}}]
Taking $\lambda<0$, we introduce the following function
\begin{equation}\label{defw}
\psi_\lambda(x):=\left\{\begin{array}{ll}
(u-u_\lambda)^+(x), & \quad {\mbox{ if }} x\in\Sigma_\lambda, \\
(u-u_\lambda)^-(x), & \quad {\mbox{ if }}x\in\R^N\setminus\Sigma_\lambda,
\end{array} \right.
\end{equation}
where~$(u-u_\lambda)^+:=\max\{u-u_\lambda,0\}$ and~$(u-u_\lambda)^-:=\min\{u-u_\lambda,0\}$. We set
\begin{equation}\label{4.3bis}
\begin{split}
&\mathcal{A}_\lambda\,:=\, \mbox{supp} \,\,\psi_\lambda(x)\cap \Sigma_\lambda, \qquad\qquad\qquad\qquad
\mathcal{A}_\lambda^c\,:=\,\Sigma_\lambda\setminus \mathcal{A}_\lambda,\\
&\mathcal{B}_\lambda\,:=\, \mbox{supp} \,\,\psi_\lambda(x)\cap \Big(\R^N\setminus\Sigma_\lambda\Big),\qquad\qquad\,\,\,\,
\mathcal{B}_\lambda^c\,:=\,\Big(\R^N\setminus\Sigma_\lambda\Big)\setminus \mathcal{B}_\lambda\,.\\
\end{split}
\end{equation}
It is straightforward to observe that
\begin{equation}\label{refle}
{\mbox{$\mathcal B_\lambda$ is the reflection of~$\mathcal A_\lambda$.}}
\end{equation}
Owing to Lemma \ref{hfksdkhfksfhkfhdjb}, there exists~$\rho=\rho(\lambda)>0$, such that
\begin{equation}\nonumber
u<u_\lambda\quad \text{in }\,\, B_{\rho}(0_{\lambda})\subset\Sigma_\lambda,
\end{equation}
so that
\begin{equation}\label{nonzerosupp}
0\notin \mathcal{A}_\lambda\cup\mathcal{B}_\lambda\qquad\text{and}\qquad 0_\lambda\notin \mathcal{A}_\lambda\cup\mathcal{B}_\lambda\,.
\end{equation}

\textbf{Step 1.} The proof proceeds by establishing the following claim:
\begin{equation}\label{claim}
{\mbox{$\psi_\lambda\equiv 0$ for $\lambda<0$ with~$|\lambda|$ sufficiently large.}}
\end{equation}
The proof begins by observing that~$\psi_\lambda$ (defined in \eqref{defw}) is an element of~$\dot{H}^s(\mathbb{R}^N)$. Recalling \eqref{nonzerosupp}, it follows that $\psi_\lambda$ can be employed as a test function in the weak formulations of \eqref{Eq:P} and \eqref{hgdhgdhfgjssfgsf}. This leads to
\begin{equation}\label{eq:M1}
   \begin{split}
       &\frac{C_{N,s}}{2}\int_{\mathbb{R}^N}\int_{\mathbb{R}^N}\frac{(u(x)-u(y))(\psi_\lambda(x)-\psi_\lambda(y))}{|x-y|^{N+2s}}\,dx\,dy \\\nonumber
=&\vartheta\int_{\mathbb{R}^N}\frac{u}{|x|^{2s}}\psi_\lambda \,dx+\int_{\mathbb{R}^N}V(x)u^{2^*_s-2}\psi_\lambda \,dx,
   \end{split}
\end{equation}
and
\begin{equation}
    \begin{split}
        &\frac{C_{N,s}}{2}\int_{\mathbb{R}^N}\int_{\mathbb{R}^N}\frac{(u_\lambda(x)-u_\lambda(y))
(\psi_\lambda(x)-\psi_\lambda(y))}{|x-y|^{N+2s}}\,dx\,dy\\\nonumber
=&\vartheta\int_{\mathbb{R}^N}\frac{u_\lambda}
{|x_\lambda|^{2s}}\psi_\lambda \,dx+\int_{\mathbb{R}^N}V_\lambda(x)u_\lambda^{2^*_s-2}\psi_\lambda \,dx.
    \end{split}
\end{equation}

Subtracting the above two equations, we obtain
\begin{equation}\label{eq:M2}
    \begin{split}
        &\frac{C_{N,s}}{2}\int_{\mathbb{R}^N}\int_{\mathbb{R}^N}\frac{\Big((u(x)-u_\lambda(x))-(u(y)-u_\lambda(y))\Big)
\Big(\psi_\lambda(x)-\psi_\lambda(y)\Big)}{|x-y|^{N+2s}}\,dx\,dy\\
=&\vartheta\int_{\mathbb{R}^N}\left(\frac{u}{|x|^{2s}}-\frac{u_\lambda}{|x_\lambda|^{2s}}\right)\psi_\lambda\, dx+\int_{\mathbb{R}^N}(V(x)u^{2^*_s-2}-V_\lambda(x)u_\lambda^{2^*_s-2})\psi_\lambda\, dx\\
\leq&\vartheta\int_{\mathbb{R}^N}\frac{(u-u_\lambda)}{|x|^{2s}}\psi_\lambda \, dx+\int_{\mathbb{R}^N}(V(x)u^{2^*_s-2}-V_\lambda(x)u_\lambda^{2^*_s-2})\psi_\lambda\,dx,\\
    \end{split}
\end{equation}
since $|x|\geq|x_\lambda|$ and~$\psi_\lambda\ge0$ in~$\Sigma_\lambda$, and~$|x|\leq|x_\lambda|$ and~$\psi_\lambda\le0$ outside $\Sigma_\lambda$.

Then, calculate that
\begin{equation}\label{eq:M3}
\begin{split}
&\int_{\mathbb{R}^N}\int_{\mathbb{R}^N}
\frac{\Big((u(x)-u_\lambda(x))-(u(y)-u_\lambda(y))\Big)\Big(\psi_\lambda(x)-\psi_\lambda(y)\Big)}{|x-y|^{N+2s}}\,dx\,dy\\
=\,&\int_{\mathbb{R}^N}\int_{\mathbb{R}^N}
\frac{\Big(\psi_\lambda(x)-\psi_\lambda(y)\Big)^2}{|x-y|^{N+2s}}\,dx\,dy\\
&\quad +\int_{\mathbb{R}^N}\int_{\mathbb{R}^N} \Big(\big(u(x)-u_\lambda(x))-(u(y)-u_\lambda(y)\big)-\big(\psi_\lambda(x)-\psi_\lambda(y)\big)\Big)\\
&\qquad\quad\times\frac{\Big(\psi_\lambda(x)-\psi_\lambda(y)\Big)}{|x-y|^{N+2s}}\,dx\,dy\\
=\,& \int_{\mathbb{R}^N}\int_{\mathbb{R}^N}
\frac{\Big(\psi_\lambda(x)-\psi_\lambda(y)\Big)^2}{|x-y|^{N+2s}}\,dx\,dy+\int_{\mathbb{R}^N}\int_{\mathbb{R}^N}
\frac{\mathcal{W}(x,y)}{|x-y|^{N+2s}}\,dx\,dy,
\end{split}
\end{equation}
where
\[
\mathcal{W}(x,y)\,:=\,\Big(\big(u(x)-u_\lambda(x))-(u(y)-u_\lambda(y)\big)-
\big(\psi_\lambda(x)-\psi_\lambda(y)\big)\Big)\Big(\psi_\lambda(x)-\psi_\lambda(y)\Big)\,.
\]

Now, we claim that
\begin{equation}\label{dfjhgjgfjfdecom}
\int_{\mathbb{R}^N}\int_{\mathbb{R}^N}
\frac{\mathcal{W}(x,y)}{|x-y|^{N+2s}}\,dx\,dy\geq 0\,.
\end{equation}
To prove \eqref{dfjhgjgfjfdecom}, we use the decomposition
\begin{equation}\nonumber
\begin{split}
\mathbb{R}^N\times \mathbb{R}^N\,=\,\left( \mathcal{A}_\lambda\cup \mathcal{A}_\lambda^c\cup\mathcal{B}_\lambda\cup
\mathcal{B}_\lambda^c\right)\times \left( \mathcal{A}_\lambda\cup \mathcal{A}_\lambda^c\cup\mathcal{B}_\lambda\cup
\mathcal{B}_\lambda^c\right),
\end{split}
\end{equation}
where~$\mathcal{A}_\lambda$, $\mathcal{A}_\lambda^c$, $\mathcal{B}_\lambda$
and~$\mathcal{B}_\lambda^c$ have been introduced in~\eqref{4.3bis}.
This yields
\begin{equation*}
    \mathcal{W}(x,y)=
    \begin{cases}
          \begin{aligned}
              &-\big(u(x)-u_\lambda(x)\big)\psi_\lambda(y)\quad&\text{in}\quad\big(\mathcal{A}_\lambda^c \times \mathcal{A}_\lambda\big)\cup \big(\mathcal{B}_\lambda^c \times \mathcal{A}_\lambda\big)\\
            &&\quad\cup\big(\mathcal{A}_\lambda^c \times \mathcal{B}_\lambda\big)\cup\big(\mathcal{B}_\lambda^c \times \mathcal{B}_\lambda\big),\\
        &-\big(u(y)-u_\lambda(y)\big)\psi_\lambda(x)\quad&\text{in}\quad\big(\mathcal{A}_\lambda \times \mathcal{A}_\lambda^c\big)\cup\big(\mathcal{B}_\lambda \times \mathcal{A}_\lambda^c\big)\\
        &&\quad\cup \big(\mathcal{A}_\lambda \times \mathcal{B}_\lambda^c\big)\cup\big(\mathcal{B}_\lambda \times \mathcal{B}_\lambda^c\big),\\
       &0 &\mbox{elsewhere}.
          \end{aligned}
    \end{cases}
\end{equation*}

We observe that
\begin{equation}\label{dasdwefg}
\int_{\mathcal{A}_\lambda^c}\int_{\mathcal{A}_\lambda}
\frac{\mathcal{W}(x,y)}{|x-y|^{N+2s}}\,dx\,dy+
\int_{\mathcal{B}_\lambda^c}\int_{\mathcal{A}_\lambda}
\frac{\mathcal{W}(x,y)}{|x-y|^{N+2s}}\,dx\,dy
\geq 0\,.
\end{equation}
Actually, note that, if~$x\in\mathcal A^c_\lambda$ and~$y\in\mathcal A_\lambda$,
 it follows that~$\mathcal W(x,y)\ge0$, and furthermore
\begin{eqnarray*}
\mathcal W(x,y)&=&-\big(u(x)-u_\lambda(x)\big)\psi_\lambda(y)\\
&=&-\big(u_\lambda(x_\lambda)-u(x_\lambda)\big)\psi_\lambda(y)\\
&=& \big(u(x_\lambda)-u_\lambda(x_\lambda)\big)\psi_\lambda(y)\\
&=&-\mathcal W(x_\lambda,y).
\end{eqnarray*}
Additionally,~$|x-y|\leq|x_\lambda-y|$ in~$\mathcal{A}_\lambda^c \times \mathcal{A}_\lambda$. Thus, \eqref{refle} implies that
\begin{eqnarray*}
&&\int_{\mathcal{A}_\lambda^c}\int_{\mathcal{A}_\lambda}
\frac{\mathcal{W}(x,y)}{|x-y|^{N+2s}}\,dx\,dy+
\int_{\mathcal{B}_\lambda^c}\int_{\mathcal{A}_\lambda}
\frac{\mathcal{W}(x,y)}{|x-y|^{N+2s}}\,dx\,dy\\
&&\qquad =\int_{\mathcal{A}_\lambda^c}\int_{\mathcal{A}_\lambda}
\frac{\mathcal{W}(x,y)}{|x-y|^{N+2s}}\,dx\,dy+
\int_{\mathcal{A}_\lambda^c}\int_{\mathcal{A}_\lambda}
\frac{\mathcal{W}(x_\lambda,y)}{|x_\lambda-y|^{N+2s}}\,dx\,dy\\
&&\qquad =\int_{\mathcal{A}_\lambda^c}\int_{\mathcal{A}_\lambda}
\mathcal W(x,y)\left[\frac{1}{|x-y|^{N+2s}}-\frac{1}{|x_\lambda-y|^{N+2s}}\right]\,dx\,dy\ge 0,
\end{eqnarray*}
which  yields \eqref{dasdwefg}.

Following a similar argument, we can derive the following result:
\[
\int_{\mathcal{A}_\lambda}\int_{\mathcal{A}_\lambda^c}
\frac{\mathcal{W}(x,y)}{|x-y|^{N+2s}}\,dx\,dy+
\int_{\mathcal{B}_\lambda}\int_{\mathcal{A}_\lambda^c}
\frac{\mathcal{W}(x,y)}{|x-y|^{N+2s}}\,dx\,dy
\geq 0,
\]
\[
\int_{\mathcal{A}_\lambda^c}\int_{\mathcal{B}_\lambda}
\frac{\mathcal{W}(x,y)}{|x-y|^{N+2s}}\,dx\,dy+
\int_{\mathcal{B}_\lambda^c}\int_{\mathcal{B}_\lambda}
\frac{\mathcal{W}(x,y)}{|x-y|^{N+2s}}\,dx\,dy
\geq 0,
\]
and
\[
\int_{\mathcal{A}_\lambda}\int_{\mathcal{B}_\lambda^c}
\frac{\mathcal{W}(x,y)}{|x-y|^{N+2s}}\,dx\,dy+
\int_{\mathcal{B}_\lambda}\int_{\mathcal{B}_\lambda^c}
\frac{\mathcal{W}(x,y)}{|x-y|^{N+2s}}\,dx\,dy
\geq 0.
\]
Combining the inequalities above, we derive \eqref{dfjhgjgfjfdecom}.
It therefore follows from \eqref{eq:M3} and \eqref{dfjhgjgfjfdecom} that
\begin{equation}\label{eq:M333}
\begin{split}
&\frac {C_{N,s}}{2}\int_{\mathbb{R}^N}\int_{\mathbb{R}^N}\frac{(\psi_\lambda(x)-\psi_\lambda(y))^2}{|x-y|^{N+2s}}\,dx\,dy\,\\
\leq&\frac {C_{N,s}}{2}\int_{\mathbb{R}^N}\int_{\mathbb{R}^N}
\frac{\Big((u(x)-u_\lambda(x))-(u(y)-u_\lambda(y))\Big)\Big(\psi_\lambda(x)-\psi_\lambda(y)\Big)}{|x-y|^{N+2s}}\,dx\,dy.
\end{split}
\end{equation}
It follows from a combination of \eqref{eq:M2}, \eqref{eq:M333} and the identity $(u-u_\lambda)\psi_\lambda=\psi_\lambda^2$ in $\mathbb{R}^N$ that
\begin{equation}\label{eq:M22}
    \begin{split}
        &\frac{C_{N,s}}{2}\int_{\mathbb{R}^N}\int_{\mathbb{R}^N}\frac{(\psi_\lambda(x)-\psi_\lambda(y))^2}{|x-y|^{N+2s}}\,dx\,dy \\
\le &\vartheta\int_{\mathbb{R}^N}\frac{\psi_\lambda^2}{|x|^{2s}} \,dx+\int_{\mathbb{R}^N}(V(x)u^{2^*_s-2}-V_\lambda(x)u_\lambda^{2^*_s-2})\psi_\lambda\,dx.
    \end{split}
\end{equation}
An application of the Hardy inequality yields
\begin{equation}\label{eq:M4}
\vartheta\int_{\mathbb{R}^N}\frac{\psi_\lambda^2}{|x|^{2s}} \,dx\leq \frac{\vartheta}{\Lambda_{N,s}}\frac{C_{N,s}}{2}\int_{\mathbb{R}^N}\int_{\mathbb{R}^N}\frac{(\psi_\lambda(x)-\psi_\lambda(y))^2}{|x-y|^{N+2s}}\,dx\,dy.
\end{equation}
Moreover, we observe that $\psi_\lambda$ vanishes on $\mathcal A^c_\lambda\cup\mathcal B^c_\lambda$. Consequently, we arrive at
\begin{equation}\label{eq:M5}
\begin{split}
   &\int_{\mathbb{R}^N}(V(x)u^{2^*_s-2}-V_\lambda(x)u_\lambda^{2^*_s-2})\psi_\lambda\,dx\\
   =&\int_{\mathbb{R}^N}V(x)(u^{2^*_s-2}(x)-u_\lambda^{2^*_s-2}(x))\psi_\lambda\,dx+\int_{\mathbb{R}^N}(V(x)-V_\lambda(x))u_\lambda^{2^*_s-2}(x)\psi_\lambda\,dx.
\end{split}
\end{equation}
Since $|x-y_\lambda|=|x_\lambda-y|$ and $|x-y|=|x_\lambda-y_\lambda|$, by calculating, we obtain
\begin{align*}
    V(x)=\int_{\mathbb{R}^N} \frac{u^{2^*_s-1}(y)}{|x-y|^{N-2s}}\, dy
    &= \int_{\Sigma_\lambda} \frac{u^{2^*_s-1}(y)}{|x-y|^{N-2s}}\, dy +\int_{\mathbb{R}^N \setminus \Sigma_\lambda} \frac{u^{2^*_s-1}(y)}{|x-y|^{N-2s}}\, dy\\
    &= \int_{\Sigma_\lambda} \frac{u^{2^*_s-1}(y)}{|x-y|^{N-2s}}\, dy +\int_{\Sigma_\lambda} \frac{u_\lambda^{2^*_s-1}(y)}{|x_\lambda-y|^{N-2s}}\, dy,
\end{align*}
and
\begin{align*}
    V_\lambda(x)=\int_{\mathbb{R}^N} \frac{u^{2^*_s-1}(y)}{|x_\lambda-y|^{N-2s}}\, dy
    &= \int_{\Sigma_\lambda} \frac{u^{2^*_s-1}(y)}{|x_\lambda-y|^{N-2s}}\, dy +\int_{\mathbb{R}^N \setminus \Sigma_\lambda} \frac{u^{2^*_s-1}(y)}{|x_\lambda-y|^{N-2s}}\, dy\\
    &= \int_{\Sigma_\lambda} \frac{u^{2^*_s-1}(y)}{|x_\lambda-y|^{N-2s}}\, dy +\int_{\Sigma_\lambda} \frac{u_\lambda^{2^*_s-1}(y)}{|x-y|^{N-2s}}\, dy.
\end{align*}
Observing that $|x-y|<|x_\lambda-y|$ for every $x, y \in \Sigma_\lambda$ and $u(x)<u_\lambda(x)$ in $B_\rho(0_\lambda)$, we set $\Sigma^{'}_\lambda:=\Sigma_\lambda \setminus B_\rho(0_\lambda)$. Recalling that ${2^*_s-1}=\frac{N+2s}{N-2s}>1$, by subtracting the above two formulae, one has
\begin{equation}\label{minus}
    \begin{aligned}
        V(x)-V_\lambda(x)&= \int_{\mathbb{R}^N} \frac{u^{2^*_s-1}(y)}{|x-y|^{N-2s}}\, dy-\int_{\mathbb{R}^N} \frac{u_\lambda^{2^*_s-1}(y)}{|x_\lambda-y|^{N-2s}}\, dy \\\nonumber
        &=\int_{\Sigma_\lambda} \left(\frac{1}{|x-y|^{N-2s}}-\frac{1}{|x_\lambda-y|^{N-2s}}\right)(u^{2^*_s-1}(y)-u_\lambda^{2^*_s-1}(y))\, dy\\\nonumber
        &\leq \int_{\Sigma_\lambda^{'}} \frac{1}{|x-y|^{N-2s}}(u^{2^*_s-1}(y)-u_\lambda^{2^*_s-1}(y))^{+}\, dy\\\nonumber
        &\leq (2^*_s-1)\int_{\Sigma_\lambda^{'}} \frac{u^{2^*_s-2}(y)\cdot (u-u_\lambda)^{+}(y)}{|x-y|^{N-2s}}\, dy.
    \end{aligned}
\end{equation}
Using the Hardy-Littlewood-Sobolev and the H$\ddot{\mathrm{o}}$lder inequality, we obtain
\begin{eqnarray}\label{C_1term}\nonumber
    &&\int_{\mathbb{R}^N}(V(x)-V_\lambda(x))u_\lambda^{2^*_s-2}(x)\psi_\lambda\,dx\\\nonumber
    &\leq&(2^*_s-1)\int_{\mathcal{A}_\lambda}\int_{\mathcal{A}_\lambda} \frac{u^{2^*_s-2}(y)\cdot (u-u_\lambda)^{+}(y)}{|x-y|^{N-2s}}\cdot u^{2^*_s-2}(x) \psi_\lambda(x)\,dxdy\\
    &&+(2^*_s-1)\int_{\mathcal{B}_\lambda}\int_{\mathcal{A}_\lambda} \frac{u^{2^*_s-2}(y)\cdot (u-u_\lambda)^{+}(y)}{|x-y|^{N-2s}}\cdot u_\lambda^{2^*_s-2}(x) \psi_\lambda(x)\,dxdy\\\nonumber
    &\leq & C_1\|u^{2^*_s-2}\cdot \psi_\lambda\|_{L^{\frac{2^*_s}{2^*_s-1}}(\mathcal{A}_\lambda)}^2+C_1\|u^{2^*_s-2}\cdot \psi_\lambda\|_{L^{\frac{2^*_s}{2^*_s-1}}(\mathcal{A}_\lambda)}\cdot\|u^{2^*_s-2}_\lambda\cdot \psi_\lambda\|_{L^{\frac{2^*_s}{2^*_s-1}}(\mathcal{B}_\lambda)}\\\nonumber
    &\leq & C_1^{'}\|u\|_{L^{2_s^{*}}(\mathcal{A}_\lambda)}^{2(2_s^{*}-2)}\cdot\|\psi_\lambda\|_{L^{2_s^{*}}(\mathbb{R}^N)}^2.
\end{eqnarray}

\rev{Concerning the first term in the right hand side of \eqref{eq:M5}, we first locate the support of $\psi_\lambda$, and then distinguish the two ranges $2^*_s-2\ge1$ and $0<2^*_s-2<1$.}

\rev{We begin with the geometry of the reflection. Since $\lambda<0$, if $x\in\Sigma_\lambda$ then $x_1<\lambda$ and
\[
(x_\lambda)_1=2\lambda-x_1>\lambda,\qquad |x_\lambda|^2=|x|^2+4\lambda(\lambda-x_1)<|x|^2,
\]
so $x_\lambda\in\mathbb{R}^N\setminus\Sigma_\lambda$ and $|x_\lambda|<|x|$. If $x\in\mathbb{R}^N\setminus\Sigma_\lambda$, then $x_1\ge\lambda$ and the two inequalities above are reversed. In particular $|x_\lambda|\ge|x|$, and $x_\lambda\in\Sigma_\lambda$ whenever $x_1>\lambda$. Notice also that $z\in\Sigma_\lambda$ implies $|z|>|\lambda|$.}

\rev{We next record the two-sided estimate for $u$ which follows from \eqref{eq:sdafdsfa}. Fix $R_1\ge1$ as in \eqref{two-sided} and, enlarging $C$ if necessary, assume $c\le C$, and set
\[
c_1:=\min\Bigl\{c\,2^{-\frac{N-2s}{2}},\ c\bigl(R_1^{1-\eta_\vartheta}(1+R_1^{2\eta_\vartheta})\bigr)^{-\frac{N-2s}{2}}\Bigr\},\qquad c_2:=C .
\]
Then $0<c_1\le c_2$ and
\begin{equation}\label{C2-nearfar}
u(x)\ge c_1\quad\text{for } 0<|x|\le R_1,
\qquad
c_1|x|^{-\beta_\infty}\le u(x)\le c_2|x|^{-\beta_\infty}\quad\text{for } |x|\ge R_1 .
\end{equation}
Indeed, if $|x|\le R_1$ the factor $|x|^{1-\eta_\vartheta}(1+|x|^{2\eta_\vartheta})$ is at most $R_1^{1-\eta_\vartheta}(1+R_1^{2\eta_\vartheta})$, while if $|x|\ge R_1\ge1$ it lies between $|x|^{1+\eta_\vartheta}$ and $2|x|^{1+\eta_\vartheta}$, and $(1+\eta_\vartheta)\frac{N-2s}{2}=\beta_\infty$. In other words, \eqref{two-sided} holds with this $R_1$ and with the constants $c_1,c_2$ defined above, so Lemma~\ref{lem:SharpV} applies.}

\rev{We now show that $\mathcal A_\lambda\cup\mathcal B_\lambda$ lies at distance comparable to $|\lambda|$ from the origin. Set
\[
\Lambda_0:=\max\Bigl\{R_1,\Bigl(\frac{c_2}{c_1}\Bigr)^{1/\beta_\infty}\Bigr\},\qquad
c_0:=\Bigl(\frac{c_1}{c_2}\Bigr)^{1/\beta_\infty}\in(0,1] .
\]
We claim that
\begin{equation}\label{C2-location}
\lambda<-\Lambda_0\quad\Longrightarrow\quad
\mathcal A_\lambda\cup\mathcal B_\lambda\subset\bigl\{|x|>R_1\bigr\}\cap\bigl\{|x_\lambda|>R_1\bigr\},
\qquad |x|,\,|x_\lambda|\ge c_0|\lambda| .
\end{equation}
Let $\lambda<-\Lambda_0$ and $x\in\mathcal A_\lambda\cup\mathcal B_\lambda$. Recall that $u(x)>u(x_\lambda)$ if $x\in\mathcal A_\lambda$, and that $u(x)<u(x_\lambda)$ if $x\in\mathcal B_\lambda$.

One of the two points $x$ and $x_\lambda$ always lies in $\{|z|>R_1\}$. If $x\in\mathcal A_\lambda$, then $x\in\Sigma_\lambda$ and $|x|>|\lambda|>\Lambda_0\ge R_1$. If $x\in\mathcal B_\lambda$, then $x_1>\lambda$, hence $x_\lambda\in\Sigma_\lambda$ and $|x_\lambda|>|\lambda|>\Lambda_0\ge R_1$.

The other point cannot lie in $B_{R_1}$. Let first $x\in\mathcal A_\lambda$ and suppose that $|x_\lambda|\le R_1$. Then \eqref{C2-nearfar} gives $u(x_\lambda)\ge c_1$, whereas $u(x)\le c_2|x|^{-\beta_\infty}\le c_2|\lambda|^{-\beta_\infty}<c_1$, because $|\lambda|>\Lambda_0\ge(c_2/c_1)^{1/\beta_\infty}$. This contradicts $u(x)>u(x_\lambda)$, so $|x_\lambda|>R_1$. Let now $x\in\mathcal B_\lambda$ and suppose that $|x|\le R_1$. Then $u(x)\ge c_1$, whereas $u(x_\lambda)\le c_2|x_\lambda|^{-\beta_\infty}\le c_2|\lambda|^{-\beta_\infty}<c_1$. This contradicts $u(x)<u(x_\lambda)$, so $|x|>R_1$.

Both $x$ and $x_\lambda$ therefore satisfy \eqref{C2-nearfar}, and comparing the two bounds across $u(x)$ and $u(x_\lambda)$ gives the ratio of their moduli. If $x\in\mathcal A_\lambda$, then
\[
c_1|x_\lambda|^{-\beta_\infty}\le u(x_\lambda)<u(x)\le c_2|x|^{-\beta_\infty},
\]
whence $|x_\lambda|>(c_1/c_2)^{1/\beta_\infty}|x|>(c_1/c_2)^{1/\beta_\infty}|\lambda|=c_0|\lambda|$, while $|x|>|\lambda|\ge c_0|\lambda|$. If $x\in\mathcal B_\lambda$, then
\[
c_1|x|^{-\beta_\infty}\le u(x)<u(x_\lambda)\le c_2|x_\lambda|^{-\beta_\infty},
\]
whence $|x|>(c_1/c_2)^{1/\beta_\infty}|x_\lambda|>(c_1/c_2)^{1/\beta_\infty}|\lambda|=c_0|\lambda|$, while $|x_\lambda|>|\lambda|\ge c_0|\lambda|$. This proves \eqref{C2-location}. The threshold $\Lambda_0$ depends only on $N,s,\vartheta$ and on the fixed $R_1$, and not on $\lambda$.}

\rev{We distinguish the two ranges $2^*_s-2\ge1$ and $0<2^*_s-2<1$. If $2^*_s-2=1$, then $u^{2^*_s-2}-u_\lambda^{2^*_s-2}=u-u_\lambda$ and
$\int_{\mathbb{R}^N}V(u-u_\lambda)\psi_\lambda\le\|V\|_{L^{2^*_s}(\mathcal A_\lambda\cup\mathcal B_\lambda)}\|\psi_\lambda\|^2_{L^{2^*_s}}$,
which tends to zero by \eqref{C2-location} and $V\in L^{2^*_s}$. Hence we may assume $2^*_s-2>1$ in what follows.}

\rev{\textbf{Case 1. ${2^*_s-2} > 1$.}} Since $t\mapsto t^{2^*_s-2}$ is convex, the Mean Value Theorem and H\"older's inequality give
\begin{eqnarray}\label{C_2term}\nonumber
    &&\int_{\mathbb{R}^N}V(x)(u^{2^*_s-2}(x)-u_\lambda^{2^*_s-2}(x))\psi_\lambda\,dx\\\nonumber
    &=& \int_{\mathcal{A}_\lambda}V(x)(u^{2^*_s-2}(x)-u_\lambda^{2^*_s-2}(x))\psi_\lambda\,dx +\int_{\mathcal{B}_\lambda}V(x)(u^{2^*_s-2}(x)-u_\lambda^{2^*_s-2}(x))\psi_\lambda\,dx \\\nonumber
    &\leq&C_2\int_{\mathcal{A}_\lambda}V(x)u^{2^*_s-3}(x)\psi_\lambda^2\,dx+C_2\int_{\mathcal{B}_\lambda}V(x)u^{2^*_s-3}_\lambda(x)\psi_\lambda^2\,dx\\
    &\leq&C_2\|V(x)\|_{L^{2_s^{*}}(\mathcal{A}_\lambda)}\|u^{2^*_s-3}\|_{L^{\frac{2_s^{*}}{2^*_s-3}}(\mathcal{A}_\lambda)}\|\psi_\lambda^2\|_{L^{\frac{2_s^{*}}{2}}(\mathcal{A}_\lambda)}\\\nonumber
    &&+C_2\|V(x)\|_{L^{2_s^{*}}(\mathcal{B}_\lambda)}\|u^{2^*_s-3}_\lambda\|_{L^{\frac{2_s^{*}}{2^*_s-3}}(\mathcal{B}_\lambda)}\|\psi_\lambda^2\|_{L^{\frac{2_s^{*}}{2}}(\mathcal{B}_\lambda)}\\\nonumber
    &\leq&C_2\|V(x)\|_{L^{2_s^{*}}(\mathbb{R}^N)}\|u\|_{L^{2_s^{*}}(\mathcal{A}_\lambda)}^{2^*_s-3}\|\psi_\lambda\|_{L^{2_s^{*}}(\mathcal{A}_\lambda)}^2\\\nonumber
    &&+C_2\|V(x)\|_{L^{2_s^{*}}(\mathbb{R}^N)}\|u_\lambda\|_{L^{2_s^{*}}(\mathcal{B}_\lambda)}^{2^*_s-3}\|\psi_\lambda\|_{L^{2_s^{*}}(\mathcal{B}_\lambda)}^2\\\nonumber
    &\leq& C_2^{'}\|u\|_{L^{2_s^{*}}(\mathcal{A}_\lambda)}^{2^*_s-3}\|\psi_\lambda\|_{L^{2_s^{*}}(\mathbb{R}^N)}^2.
\end{eqnarray}
In the last line we used $V\in L^{2^*_s}(\R^N)$ and, by \eqref{refle}, $\int_{\mathcal A_\lambda}u^{2^*_s}dx=\int_{\mathcal B_\lambda}u_\lambda^{2^*_s}dx$.

\rev{\textbf{Case 2. $0<2^*_s-2<1$.}
Here $q:=2^*_s-2\in(0,1)$ and $q-1<0$, so the quotient $(u^{q}-u_\lambda^{q})/(u-u_\lambda)$ is unbounded where $u$ and $u_\lambda$ vanish. Since $\psi_\lambda>0$ on $\mathcal A_\lambda$, $\psi_\lambda<0$ on $\mathcal B_\lambda$, $\min\{u,u_\lambda\}=u_\lambda$ on $\mathcal A_\lambda$ and $\min\{u,u_\lambda\}=u$ on $\mathcal B_\lambda$, for every $x\in\mathcal A_\lambda\cup\mathcal B_\lambda$ one has
\[
|u^{q}(x)-u_\lambda^{q}(x)|\le q\min\{u(x),u_\lambda(x)\}^{q-1}|u(x)-u_\lambda(x)| .
\]
Multiplying by $|\psi_\lambda(x)|=|u(x)-u_\lambda(x)|$ and using $(u^{q}-u_\lambda^{q})\psi_\lambda\le|u^{q}-u_\lambda^{q}|\,|\psi_\lambda|$, we obtain
\begin{equation}\label{C2-sublinear}
\int_{\mathbb{R}^N}V(x)\big(u^{q}(x)-u_\lambda^{q}(x)\big)\psi_\lambda\,dx
\le q\int_{\mathcal A_\lambda\cup\mathcal B_\lambda}V(x)\min\{u,u_\lambda\}^{q-1}(x)\,\psi_\lambda^2(x)\,dx .
\end{equation}

Let $|\lambda|>\Lambda_0$ and $x\in\mathcal A_\lambda\cup\mathcal B_\lambda$. By \eqref{C2-location} and Lemma~\ref{lem:SharpV}, $V(x)\le C|x|^{-\gamma_V}$. Moreover $\min\{u,u_\lambda\}(x)\ge c_1|x|^{-\beta_\infty}$: on $\mathcal A_\lambda$ we have $u_\lambda(x)=u(x_\lambda)\ge c_1|x_\lambda|^{-\beta_\infty}$, and $|x_\lambda|<|x|$ yields $u_\lambda(x)\ge c_1|x|^{-\beta_\infty}$. On $\mathcal B_\lambda$, this is the lower bound in \eqref{C2-nearfar}. Consequently
\begin{equation}\label{C2-weight}
V(x)\min\{u,u_\lambda\}^{q-1}(x)\le C|x|^{-\gamma},\qquad \gamma:=\gamma_V-\beta_\infty(1-q).
\end{equation}

It remains to check that $\gamma>2s$, which is where $q<1$ enters. Since $\gamma_V=\min\{N-2s,(2^*_s-1)\beta_\infty-2s\}$ and $q=4s/(N-2s)$, relation \eqref{C2-weight} reads $\gamma=\min\{2q\beta_\infty-2s,\,N-2s-\beta_\infty(1-q)\}$. As $\beta_\infty>2s/q$ and $\beta_\infty<N-2s$, while $q<1$ gives $(N-2s)q=4s>2s$, we obtain
\[
\gamma>\min\{2s,\,(N-2s)q\}=2s .\]

Finally, recall that $\|\psi_\lambda^2\|_{L^{N/(N-2s)}}=\|\psi_\lambda\|^2_{L^{2^*_s}(\mathbb{R}^N)}$. Since $\gamma>2s$,
\[
\int_{|x|\ge c_0|\lambda|}|x|^{-\gamma\frac{N}{2s}}\,dx=C|\lambda|^{-(\gamma-2s)\frac{N}{2s}} .
\]
Therefore, by \eqref{C2-location} and H\"older's inequality with exponents $N/(2s)$ and $N/(N-2s)$,\begin{equation*}
\begin{split}
&\int_{\mathcal A_\lambda\cup\mathcal B_\lambda}V\min\{u,u_\lambda\}^{q-1}\psi_\lambda^2\,dx\\
&\qquad\le C|\lambda|^{-(\gamma-2s)}\|\psi_\lambda\|^2_{L^{2^*_s}(\mathbb{R}^N)} .
\end{split}
\end{equation*}
Combining this with \eqref{C2-sublinear} we conclude that
\begin{equation}\label{C2-bound}
\int_{\mathbb{R}^N}V\big(u^{q}-u_\lambda^{q}\big)\psi_\lambda\,dx\le C|\lambda|^{-(\gamma-2s)}\|\psi_\lambda\|^2_{L^{2^*_s}(\mathbb{R}^N)} ,
\end{equation}
where $\gamma-2s>0$. Hence the coefficient vanishes as $\lambda\to-\infty$, and the absorption argument is as in Case 1.}

Combining~\eqref{eq:M5} with the estimate of Case 1 or Case 2, we obtain
\begin{equation}\label{Hartree}
        \int_{\mathbb{R}^N}(V(x)u^{2^*_s-2}-V_\lambda(x)u_\lambda^{2^*_s-2})\psi_\lambda\,dx
\le \Theta(\lambda)\,\|\psi_\lambda\|_{L^{2_s^{*}}(\mathbb{R}^N)}^2,
\end{equation}
where
\begin{equation}\label{Theta}
\Theta(\lambda):=
\begin{cases}
C_1^{'}\|u\|_{L^{2_s^{*}}(\mathcal{A}_\lambda)}^{2(2_s^{*}-2)}+C_2^{'}\|u\|_{L^{2_s^{*}}(\mathcal{A}_\lambda)}^{2^*_s-3}, & \fix{2^*_s-2>1},\\[1mm]
C_1^{'}\|u\|_{L^{2_s^{*}}(\mathcal{A}_\lambda)}^{2(2_s^{*}-2)}
+C_3|\lambda|^{-(\gamma-2s)}, & 0<2^*_s-2<1,
\end{cases}
\end{equation}
and $\Theta(\lambda)\to0$ as $\lambda\to-\infty$ in both cases (in the first one because
$\|u\|_{L^{2^*_s}(\mathcal A_\lambda)}\to0$ by \eqref{C2-location} and the powers are nonnegative, in the second one
by \eqref{C2-bound}). Note that the constants~$C_1$,~$C_2$,~$C_1^{'}$
and~$C_2^{'}$ are positive and independent of~$\lambda$.

Combining the inequalities in~\eqref{eq:M22},~\eqref{eq:M4} and~\eqref{Hartree} with the Sobolev embedding
$\|\psi_\lambda\|^2_{L^{2^*_s}}\le S\,G_\lambda$, where $S$ denotes the Sobolev constant and
$G_\lambda:=\iint_{\R^N\times\R^N}\frac{(\psi_\lambda(x)-\psi_\lambda(y))^2}{|x-y|^{N+2s}}\,dx\,dy$,
we obtain
\begin{equation}\label{eq:M6}
\begin{split}
    &\left(\frac{C_{N,s}}{2}-\frac{\vartheta}{\Lambda_{N,s}}\frac{C_{N,s}}{2}\right)\int_{\mathbb{R}^N}\int_{\mathbb{R}^N}\frac{(\psi_\lambda(x)-\psi_\lambda(y))^2}{|x-y|^{N+2s}}\,dx\,dy
\le S\,\Theta(\lambda)\int_{\mathbb{R}^N}\int_{\mathbb{R}^N}\frac{(\psi_\lambda(x)-\psi_\lambda(y))^2}{|x-y|^{N+2s}}\,dx\,dy.
\end{split}
\end{equation}

Given that $u\in\dot{H}^s(\mathbb{R}^N)$ (hence in~$L^{2_s^*}(\mathbb{R}^N)$), there exists some~$R>0$ such that for~$\lambda<-R$ it holds that
\begin{equation}\label{eq:This}
    S\,\Theta(\lambda)\le  \frac12\left(\frac{\rev{C}_{N,s}}{2}-\frac{\vartheta}{\Lambda_{N,s}}\frac{\rev{C}_{N,s}}{2}\right).
\end{equation}
\eqref{eq:M6} and~\eqref{eq:This} yield that
$$\int_{\mathbb{R}^N}\int_{\mathbb{R}^N}\frac{(\psi_\lambda(x)-\psi_\lambda(y))^2}{|x-y|^{N+2s}}\,dx\,dy= 0\,.$$
\rev{Hence $\psi_\lambda$ is constant. Since $\psi_\lambda$ vanishes on $\{x_1=\lambda\}$ (and, by \eqref{nonzerosupp}, also near $0_\lambda$), the constant is zero and the claim \eqref{claim} follows.}

\textbf{Step 2.} The set $\Lambda$ is now defined by
$$
\Lambda:=\{\lambda\in \mathbb{R}\,|\, u\leq u_\mu \,\text{in }\, \Sigma_\mu\,\, \forall \mu \leq \lambda \}.$$
It follows from \eqref{claim} that $\Lambda\neq\emptyset$. \rev{Moreover, $\Lambda\subset(-\infty,0]$, since for every $\lambda>0$ one has $u>u_\lambda$ in a neighborhood of the origin (where $u$ blows up by Lemma~\ref{hfksdkhfksfhkfhdjb}, while $u_\lambda$ stays bounded). Being nonempty and bounded above, $\Lambda$ has a finite supremum, which we denote by $\bar\lambda$:}
\begin{equation}\label{eq:sup}
\bar \lambda:=\sup\Lambda.
\end{equation}
We claim that
\begin{equation}\label{lambda zero}
\bar\lambda=0.
\end{equation}
Assume for contradiction that $\bar\lambda<0$, and move the plane slightly further right: we shall reach a contradiction with \eqref{eq:sup}.

First, we prove that
\begin{equation}\label{claim2}
{\mbox{$u<u_{\bar\lambda}$ \,\,in\,~$\Sigma_{\bar\lambda}$.}}
\end{equation}
It follows from continuity that the inequality $u \leq u_{\bar\lambda}$ holds throughout $\Sigma_{\bar\lambda}$ (excluding the reflected point $0_{\bar\lambda}$). Additionally, Lemma~\ref{hfksdkhfksfhkfhdjb} guarantees the existence of a constant $\rho > 0$ such that
\begin{equation}\label{bcnbvnvbcjsusehiks}
u<u_{\bar\lambda}\quad \text{in }\,\, B_{\rho}(0_{\bar\lambda})\subset\Sigma_{\bar\lambda}.
\end{equation}

Select a point~$x_0\in \Sigma_{\bar\lambda}\setminus \{0_{\bar\lambda}\}$ and fix a radius $\bar\rho>0$ such that~$B_{\bar\rho}(x_0)\subset \Sigma_{\bar\lambda}\setminus \{0_{\bar\lambda}\}$. Set
\[
\omega_{\bar\lambda}\,:=\,u_{\bar\lambda}-u.
\]
The function $\omega_{\bar\lambda}$ belongs to $\dot{H}^s(\mathbb{R}^N)\cap C(B_{\bar\rho}(x_0))$ and is nonnegative in $\Sigma_{\bar\lambda}$. Additionally, the relations $|x-y|<|x_{\bar\lambda}-y|$, $|x|\ge|x_{\bar\lambda}|$, and $u\le u_{\bar\lambda}$ hold for every pair $x, y \in \Sigma_{\bar\lambda}$.
Given any nonnegative test function $\varphi$ compactly supported in $B_{\bar\rho}(x_0)$, from the weak formulations of \eqref{Eq:P} and \eqref{hgdhgdhfgjssfgsf}, it follows that
\begin{eqnarray*}
&&\frac{C_{N,s}}{2}\int_{\mathbb{R}^N}\int_{\mathbb{R}^N}\frac{(\omega_{\bar\lambda}(x)-\omega_{\bar\lambda}(y))(\varphi(x)-\varphi(y))}{|x-y|^{N+2s}}\,dx\,dy\\
&=& \frac{C_{N,s}}{2} \int_{\mathbb{R}^N}\int_{\mathbb{R}^N}\frac{(u_{\bar\lambda}(x)-u_{\bar\lambda}(y))(\varphi(x)-\varphi(y))}{|x-y|^{N+2s}}\,dx\,dy
\\&&\qquad -
\frac{C_{N,s}}{2} \int_{\mathbb{R}^N}\int_{\mathbb{R}^N}\frac{(u(x)-u(y))(\varphi(x)-\varphi(y))}{|x-y|^{N+2s}}\,dx\,dy \\
&=& \vartheta\int_{\mathbb{R}^N}\frac{u_{\bar\lambda}(x)}{|x_{\bar\lambda}|^{2s}}\,\varphi(x)\,dx +\int_{\mathbb{R}^N}V_{\bar\lambda}(x)u_{\bar\lambda}^{2^*_s-2}(x)\varphi(x)\,dx \\&&\qquad
-
\vartheta\int_{\mathbb{R}^N}\frac{u(x)}{|x|^{2s}}\,\varphi(x)\,dx - \int_{\mathbb{R}^N}V(x)u^{2^*_s-2}(x)\varphi(x)\,dx \\
&\ge &
\vartheta\int_{\mathbb{R}^N}\frac{u_{\bar\lambda}(x)-u(x)}{|x|^{2s}}\,\varphi(x)\,dx +\int_{\mathbb{R}^N}V_{\bar\lambda}(x)\left(
u_{\bar\lambda}^{2^*_s-2}(x)- u^{2^*_s-2}(x)\right)\varphi(x)\,dx\\
&&\qquad+\int_{\mathbb{R}^N}\left(
V_{\bar\lambda}(x)- V(x)\right)u^{2^*_s-2}(x)\varphi(x)\,dx\\
&=&\vartheta\int_{\mathbb{R}^N}\frac{u_{\bar\lambda}(x)-u(x)}{|x|^{2s}}\,\varphi(x)\,dx +\int_{\mathbb{R}^N}V_{\bar\lambda}(x)\left(
u_{\bar\lambda}^{2^*_s-2}(x)- u^{2^*_s-2}(x)\right)\varphi(x)\,dx\\
&&\qquad+\int_{\mathbb{R}^N}\left(
\int_{\Sigma_{\bar\lambda}^{'}} \left(\frac{1}{|x-y|^{N-2s}}-\frac{1}{|x_{\bar\lambda}-y|^{N-2s}}\right)(u_{\bar\lambda}^{2^*_s-1}(y)-u^{2^*_s-1}(y))\, dy\right)u^{2^*_s-2}(x)\varphi(x)\,dx\\
&\ge & 0,
\end{eqnarray*}
Consequently, we obtain
$$ (-\Delta)^s \omega_{\bar\lambda}\ge 0 \quad {\mbox{ in }} B_{\bar\rho}(x_0),$$
in the weak sense.
It follows that $\omega_{\bar\lambda}$ fulfills the conditions of Proposition~\ref{gfjhbgfjhfjhjnbncbncbcnvakodkod}, and hence either $\omega_{\bar\lambda}\equiv 0$ in $\mathbb{R}^N$ or $\omega_{\bar\lambda}>0$ in $B_{\bar\rho}(x_0)$ holds.

If $\omega_{\bar\lambda}\equiv0$ in $\R^N$, then $u=u_{\bar\lambda}$ in $\R^N$, contradicting \eqref{bcnbvnvbcjsusehiks}. Hence $\omega_{\bar\lambda}>0$ in $B_{\bar\rho}(x_0)$, that is, $u<u_{\bar\lambda}$ there. Since $x_0\in\Sigma_{\bar\lambda}\setminus\{0_{\bar\lambda}\}$ was arbitrary, \eqref{claim2} follows.

\rev{Assume for contradiction that $\bar\lambda<0$. We move the plane slightly further right, to the position $\bar\lambda+\varepsilon$ with $\varepsilon>0$, and show that the comparison $u\le u_{\bar\lambda+\varepsilon}$ holds in $\Sigma_{\bar\lambda+\varepsilon}$ once $\varepsilon$ is small. Then $\bar\lambda+\varepsilon\in\Lambda$, which contradicts \eqref{eq:sup}.

Two quantities are chosen first, a radius $R$ and a width $\delta$, both independent of $\varepsilon$, and only afterwards $\varepsilon$ is taken small. Recall that \eqref{eq:M6} holds for every $\lambda<0$, with the constants $C_1^{'}$ and $C_2^{'}$ of \eqref{Theta} independent of $\lambda$. We shall make the coefficient on the right-hand side of \eqref{eq:M6}, evaluated at $\lambda=\bar\lambda+\varepsilon$, smaller than the one on the left-hand side. Then $G_{\bar\lambda+\varepsilon}=0$, that is, $\psi_{\bar\lambda+\varepsilon}\equiv0$ in $\R^N$.

Let $R>R_1$ and $0<\delta<|\bar\lambda|/2$, and set
\[
K_{R,\delta}:=\overline{B_R(0)}\cap\overline{\Sigma_{\bar\lambda-\delta}},\qquad
S_\delta:=B_R(0)\cap\bigl(\Sigma_{\bar\lambda+\varepsilon}\setminus\Sigma_{\bar\lambda-\delta}\bigr).
\]
The set $K_{R,\delta}$ is compact and does not contain the origin, and $u_{\bar\lambda}-u\ge m(R,\delta)>0$ on it by \eqref{claim2} and the continuity of $u$ on $\R^N\setminus\{0\}$. Since $u_{\bar\lambda+\varepsilon}\to u_{\bar\lambda}$ uniformly on $K_{R,\delta}$ as $\varepsilon\to0$, there is $\bar\varepsilon(R,\delta)>0$ such that
\begin{equation}\label{step2-empty}
u<u_{\bar\lambda+\varepsilon}\ \text{ on }K_{R,\delta},
\qquad\text{hence}\qquad
\psi_{\bar\lambda+\varepsilon}=0\ \text{ on }K_{R,\delta},
\end{equation}
for every $0<\varepsilon\le\bar\varepsilon(R,\delta)$. As $\mathcal A_{\bar\lambda+\varepsilon}\subset\Sigma_{\bar\lambda+\varepsilon}=\Sigma_{\bar\lambda-\delta}\cup(\Sigma_{\bar\lambda+\varepsilon}\setminus\Sigma_{\bar\lambda-\delta})$, and as $\mathcal B_{\bar\lambda+\varepsilon}\subset\{x_1\ge\bar\lambda+\varepsilon\}\subset\{x_1>\bar\lambda-\delta\}$, relation \eqref{step2-empty} gives
\begin{equation}\label{step2-split}
\mathcal A_{\bar\lambda+\varepsilon}\cup\mathcal B_{\bar\lambda+\varepsilon}
\subset\bigl\{|x|\ge R\bigr\}\cup S_\delta,
\qquad 0<\varepsilon\le\bar\varepsilon(R,\delta).
\end{equation}
Consequently
\begin{equation}\label{step2-mass}
\int_{\mathcal A_{\bar\lambda+\varepsilon}}u^{2^*_s}\,dx
\le\int_{|x|\ge R}u^{2^*_s}\,dx+\int_{S_\delta}u^{2^*_s}\,dx ,
\end{equation}
and both integrals are arbitrarily small, the first because $u\in L^{2^*_s}(\R^N)$ and the second because $|S_\delta|\le2\delta\,\omega_{N-1}R^{N-1}$ when $\varepsilon\le\delta$.

It remains to estimate the last term of \eqref{C2-sublinear} at $\lambda=\bar\lambda+\varepsilon$. Here \eqref{C2-bound} cannot be used, since $\bar\lambda+\varepsilon$ need not satisfy $|\bar\lambda+\varepsilon|>\Lambda_0$. Let $x\in\mathcal A_{\bar\lambda+\varepsilon}\cup\mathcal B_{\bar\lambda+\varepsilon}$. If $|x|\ge R_1$, then $\min\{u,u_{\bar\lambda+\varepsilon}\}(x)\ge c_1|x|^{-\beta_\infty}$: on $\mathcal A_{\bar\lambda+\varepsilon}$ this follows from \eqref{C2-nearfar}, from $|x_{\bar\lambda+\varepsilon}|<|x|$ and from $\min\{u,u_{\bar\lambda+\varepsilon}\}=u_{\bar\lambda+\varepsilon}$, while on $\mathcal B_{\bar\lambda+\varepsilon}$ it is the lower bound for $u(x)$. If $|x|\le R_1$, then $x\in S_\delta$ by \eqref{step2-split}, so that $|\bar\lambda|-\delta\le|x|\le R_1$ and $u(x)\le C(\bar\lambda,\delta)$, while $|x_{\bar\lambda+\varepsilon}|\le2(|\bar\lambda|+\delta)+R_1$, hence $\min\{u,u_{\bar\lambda+\varepsilon}\}(x)\ge c(\bar\lambda,\delta)>0$. Moreover $V(x)\le C|x|^{-\gamma_V}$ for $|x|\ge R_1$ by Lemma~\ref{lem:SharpV}, while $V(x)\le Cu(x)\le C(\bar\lambda,\delta)$ for $|x|\le R_1$ by Lemma~\ref{lem:Vleu}. We conclude that
\begin{equation}\label{step2-f}
f_{\bar\lambda+\varepsilon}:=V\min\{u,u_{\bar\lambda+\varepsilon}\}^{q-1}\le C(\bar\lambda,\delta)(1+|x|)^{-\gamma}
\end{equation}
on $\mathcal A_{\bar\lambda+\varepsilon}\cup\mathcal B_{\bar\lambda+\varepsilon}$, with $\gamma=\gamma_V-\beta_\infty(1-q)>2s$. Hence, by \eqref{step2-split} and H\"older's inequality with exponents $N/(2s)$ and $N/(N-2s)$,
\begin{equation}\label{step2-omega}
\int_{\mathcal A_{\bar\lambda+\varepsilon}\cup\mathcal B_{\bar\lambda+\varepsilon}}f_{\bar\lambda+\varepsilon}\psi_{\bar\lambda+\varepsilon}^2\,dx
\le C R^{-(\gamma-2s)}\|\psi_{\bar\lambda+\varepsilon}\|^2_{L^{2^*_s}}+\omega(\delta)\|\psi_{\bar\lambda+\varepsilon}\|^2_{L^{2^*_s}},
\end{equation}
where $\omega(\delta):=C(\bar\lambda,\delta)\bigl(1+|\bar\lambda|-\delta\bigr)^{-\gamma}|S_\delta|^{\frac{2s}{N}}$ tends to zero with $\delta$.

Combining \eqref{step2-mass} and \eqref{step2-omega} with \eqref{C2-sublinear}, we see that in Case 2 inequality \eqref{eq:M6} holds at $\lambda=\bar\lambda+\varepsilon$ with $\Theta_{\bar\lambda+\varepsilon}$ replaced by
\begin{equation}\label{step2-Theta}
\Theta^{\sharp}:=C_1^{'}\Bigl(\int_{\mathcal A_{\bar\lambda+\varepsilon}}u^{2^*_s}dx\Bigr)^{\frac{2(2^*_s-2)}{2^*_s}}
+C_3\bigl[R^{-(\gamma-2s)}+\omega(\delta)\bigr],
\end{equation}
and in Case 1 with $\Theta^{\sharp}:=C_1^{'}(\int_{\mathcal A_{\bar\lambda+\varepsilon}}u^{2^*_s}dx)^{\frac{2(2^*_s-2)}{2^*_s}}+C_2^{'}(\int_{\mathcal A_{\bar\lambda+\varepsilon}}u^{2^*_s}dx)^{\frac{2^*_s-3}{2^*_s}}$. We now choose $R$ large, then $\delta$ small, and finally $0<\varepsilon\le\min\{\bar\varepsilon(R,\delta),\delta\}$ small, so that
\[
S\,\Theta^{\sharp}<\frac12\Bigl(\frac{C_{N,s}}{2}-\frac{\vartheta}{\Lambda_{N,s}}\frac{C_{N,s}}{2}\Bigr).
\]
Then \eqref{eq:M6} gives $G_{\bar\lambda+\varepsilon}=0$, that is, $u\le u_{\bar\lambda+\varepsilon}$ in $\Sigma_{\bar\lambda+\varepsilon}$. Since the comparison at a given position implies it at every smaller one, this means that $\bar\lambda+\varepsilon\in\Lambda$, in contradiction with \eqref{eq:sup}. Thus}
\[
\bar\lambda=0\,.
\]

Applying the same argument in the $(-x_1)$-direction, and then in every direction $\nu\in S^{N-1}$, yields the radial symmetry and the monotonicity of $u$.
\end{proof}

\subrev{\medskip\noindent\textbf{Acknowledgements.}}

\subrev{\noindent Zhao Liu is supported by the NNSF of China (No.~12671135) and the Natural Science Foundation of Jiangxi Province (No.~20232ACB211002 and No.~20262BAC250058). Yingying Xiao is supported by the Natural Science Foundation of Jiangxi Province (No.~20262BAC200184) and the Science and Technology Project of Jiangxi Provincial Department of Education (No.~GJJ2501202).}

\subrev{\medskip\noindent\textbf{Declaration of generative AI and AI-assisted technologies.}}

\subrev{\noindent During the preparation of this work, the authors used generative AI tools. The authors reviewed and edited all AI-assisted output and take full responsibility for the content of the publication.}

\end{document}